\documentclass{amsart}
\usepackage{graphicx} % Required for inserting images
\usepackage{amsmath}
\usepackage{amssymb}
\usepackage{amsfonts}
\usepackage{amsthm}
\usepackage{enumerate}
\usepackage{tikz}
\usetikzlibrary{arrows}
\usetikzlibrary{positioning}

\usepackage{amscd}
\usepackage{hyperref}
\usepackage{mathrsfs}
\usepackage{xcolor}
\usepackage{setspace}
\usepackage{csquotes}
\usepackage[shortlabels]{enumitem}

\newtheorem{teo}{Theorem}[section]

\newtheorem{lema}[teo]{Lemma}
\newtheorem{claim}[teo]{Claim}
\newtheorem{cor}[teo]{Corollary}

\newtheorem{defi}[teo]{Definition}

\newtheorem{pro}[teo]{Proposition}

\newcounter{claim}
\newenvironment{claimproof}{
	\refstepcounter{claim}
\noindent\textbf{Claim \arabic{claim}.}}{\par}

\newcommand{\norm}[1]{\left\lVert#1\right\rVert}
\newcommand{\abs}[1]{\left\lvert#1\right\rvert}

\newcommand{\I}{\mathcal{I}}

\newcommand{\Exh}{\mathrm{Exh}}
\newcommand{\Lim}{\mathrm{Lim}}

\title{The bounded topology on P-ideals}
\author{}
\date{October 2026}

\thanks{{\it 2010 MSC.} 03E15, 	03E35 , 03E05, 54D55   \newline
{\it Key words and phrases.} Bounded convergence, P-ideal.\newline
{The authors gratefully acknowledge support received from a DGAPA-PAPIIT grant IN107526 and  a SECIHTI grant CBF-2025-I-898. The first author was also partially supported by the PAPIIT grant IA104124 and the SECIHTI grant CBF2023-2024-903
 }}

\address{Centro de Ciencas Matem\'aticas\\
UNAM\\
A.P. 61-3, Xangari, Morelia, Michoac\'an\\
58089, M\'exico}
\author[Guzmán]{Osvaldo Guzmán}
\author[Hru\v sák]{Michael Hru\v sák}
\author[Landeros]{Eduardo Landeros}
\author[Sáenz]{Luis Sáenz}

\begin{document}

\begin{abstract} The bounded topology $\tau_\I$ associated to (mostly P-) ideals on countable sets is studied. Among other things, it is proved that, in {\sf ZFC}:
\begin{enumerate}
    \item For a non-meager ideal $\I$, $\tau_\I$ is metrizable $\Leftrightarrow$ $\tau_\I$ is a group topology $\Leftrightarrow$ $\tau_\I$ is regular $\Leftrightarrow$ $\I$ is a P-ideal.
    
     \item For an ideal $\I$, $\tau_\I$ is metrizable $\Leftrightarrow$ there is a lower semi-continuous sub-measure $\varphi$ such that $\I\subseteq \Exh(\varphi)=\{ X: \I\restriction X$ is non-meager$\}$.

     \item Any Hausdorff tower gives an example of a non-metrizable, Fr\'echet ideal.

     \item For a Borel ideal $\I$, $\tau_\I$ is a group topology if and only if $(\I,\tau_\I)$ is metrizable or $k_\omega$.
     
\end{enumerate}

\smallskip

We also provide the following consistency results, usually by constructing (Hausdorff) towers with special combinatorial properties:

\begin{enumerate}
    \item[(5)] It is independent of {\sf ZFC} if every Hausdorff tower is regular.
    \item[(6)] It is independent of {\sf ZFC} if there is a P-ideal $\I$ such that $\tau_\I$ is a non-metrizable group topology.

    \item[(7)] It is consistent with {\sf ZFC} that there is a P-ideal $\I$ such that $\tau_\I$ is regular but not a group topology.
\end{enumerate}
\end{abstract}

\maketitle

\section{Introduction}

The paper studies the \emph{topology of bounded convergence} (the \emph{bounded topology}), on P-ideals on countable sets. More specifically, we investigate when the bounded topology on the ideals is metrizable, a group topology, or regular. 

The bounded topology for ideals on countable sets was introduced in \cite{bounded_top1} and further studied in \cite{Stevo}.  It is the strongest extension of the usual metric product topology on an ideal $\I$ that keeps all \emph{bounded} convergent sequences convergent. The idea is not new, and is motivated by the success related notions had in the study of Boolean algebras (see e.g. \cite{balcar-glowczynski-jech,balcar-jech-pazak,maharam}) and in functional analysis (e.g. \cite{aliprantis-burkinshaw, nakano}), and in the study of the Tukey order on ideals in \cite{solecki-todorcevic}.

As observed in \cite{bounded_top1}, this topology is Fréchet if and only if the ideal is a P-ideal, and questions about combinatorial properties characterizing metrizability, regularity, and the topology being a group topology were raised there. It was also proven there that if an ideal $\mathcal I=\text{Exh}(\varphi)$ for some lower semi-continuous submeasure $\varphi$, then the metric given by the sub-measure induces the bounded topology. So, by Solecki's theorem \cite{SOLECKI199951} all analytic P-ideals are (completely) metrizable, hence also regular and a topological group.

Here, we first prove (Theorem \ref{Nonmeager P ideals}) that for  a non-meager ideal $\I$, the properties of regularity, being a topological group, and metrizability are equivalent to $\I$ being a P-ideal, and to the bounded topology coinciding with the product topology on $\I$.

So, the study of the bounded topology on P-ideals, is really only interesting for meager non-analytic ones. In particular,  \emph{Hausdorff towers} provide natural examples of P-ideals that are not metrizable (Theorem \ref{Hausdorffbasic}). We prove a general metrization theorem (Theorem \ref{Metrizability teo}) which can be construed as an extension of the aforementioned theorem of Solecki, and the proof of which was outlined by Todor\v{c}evi\'c in \cite{Stevo}. Solecki's theorem can in turn be obtained as a corollary.

The study of when the bounded topology is a group topology is intimately tied to the \emph{metrizability problem} for separable Fr\'echet topological groups \cite{HRUSAK2014193}, and the study of sequential groups \cite{hrusak-shibakov, hrusak-shibakov1}. In particular, consistently all P-ideals such that $\tau_\I$ is a group topology are metrizable. Here, using the novel method of \emph{construction schemes} (see \cite{TODORCEVICConstruction}, \cite{Const_sch}) we construct a consistent example of an ideal $\I$ such that $\tau_\I$ is a non-metrizable group topology (Theorem \ref{non-met-group}) as well as an example of a Hausdorff tower generating a P-ideal $\I$ such that $\tau_\I$ is regular but not a group topology (Corollary \ref{non-group-reg}).  The question of whether Hausdorff towers are regular turns out to be independent of {\sf ZFC} (Corollary \ref{independence-regularity}). 

The diagram below summarizes our findings.

{\center

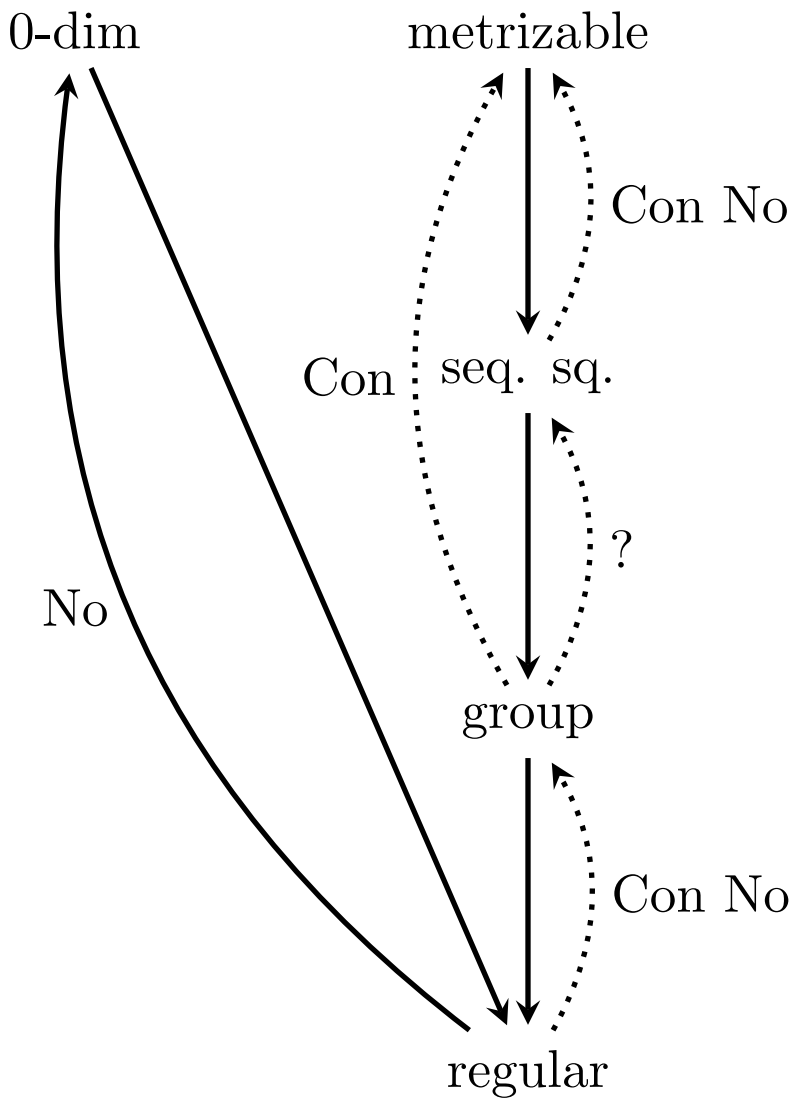
\begin{figure}[ht]

\begin{tikzpicture}[->,>=stealth,shorten >=1pt,node distance=3cm, thick]

  \node (r) {regular};
  \node (g) [above= 1.8cm of r] {group};
  \node (s) [above= 1.8cm of g] {seq. sq.};
  \node (m) [above=1.8cm of s] {metrizable};

  \node (z) [left of = m] {0-dim};

  \path[line width=1pt]
  (z) edge (r);
  
  \path[line width=1pt]
  (m) edge (s)
  %(R) edge (S)
  (s) edge (g)
  (g) edge (r);
  
  \path[line width=1pt]
(r) edge [ bend left] node[below,left] {No}(z)
(r) edge [dotted, bend right] node[right] {Con No}(g)
(g) edge [dotted, bend right] node[right] {?} (s)
(s) edge [dotted, bend right] node[right] {Con No}(m)
(g) edge [dotted, bend left] node[left] {Con}(m)
;

\end{tikzpicture}
\end{figure}
}

Of course, some open problems remain. In particular:

\begin{enumerate}
    \item Is there (in {\sf ZFC}) a P-ideal $\I$ such that $\tau_\I$ is regular but not a group topology? (We have constructed a consistent example.)
    \item Is it true that $\tau_\I$ is  a group topology if and only if $\tau_\I^2$ is sequential? (Consistently Yes.)
    \item Is there, for Borel ideals $\I$, a simple combinatorial characterization of $\tau_\I$ being regular? Is $\tau_{\mathsf{nwd}}$ regular?
    \item For Borel ideals, is $\tau_\I$ Lindel\"of if and only if $\I$ contains no uncountable strongly unbounded set?
\end{enumerate}

\section{Preliminaries}

Recall that $\mathcal F\subseteq \mathcal P(\omega)$ is a \emph{filter} if it is closed under taking supersets and under finite intersections. We shall always assume that filters contain all complements of finite sets, while not containing the empty set. Dually, $\mathcal{I}$ is an \emph{ideal} if $\mathcal{I}^*=\{\omega\setminus I: I\in \mathcal{I}\}$ is a filter, i.e. $\mathcal{}{I}$ contains all finite subsets of $\omega$, is closed under finite unions and taking subsets, and does not contain $\omega$. We denote by $\mathcal{I}^+=\{J: J\notin \mathcal{I}\}$ the set of all $\mathcal{I}$-positive subsets of $\omega$. Finally, the \emph{restriction} of the ideal (filter) to a set $X$ is $\mathcal{I}\restriction X=\{I\cap X:I\in \mathcal{I}\}$.

Recall that an ideal $\mathcal I$ is a subgroup of the boolean group $(\mathcal{P}(\omega),\triangle)$ (where $\triangle$ denotes the symmetric difference) with $\varnothing$ as the neutral element. 

We consider $\mathcal{P}(\omega)$ equipped with the natural topology $\tau$ inherited from the \emph{product topology} $\tau$ of $2^\omega$ via characteristic functions. Whenever we talk about a subset of $\mathcal{P}(\omega)$ having any descriptive theoretic property (closed, Borel, analytic, etc.) we refer to this topology.

A fundamental result that we will use, sometimes without explicit reference is: 

\begin{teo}
    Let $\mathcal I$ be an ideal. $\mathcal I$ is meager if and only if there is an interval partition $\{P_n:n\in \omega\}$ such that for  for any $I\in \mathcal I$ and for all but finitely many $n\in \omega$, $P_n\nsubseteq I$.
\end{teo}

In case $\mathcal I$ is meager, we call the interval partition $\{P_n:n\in \omega\}$ stated by the previous theorem a \textit{Talagrand partition}.

The \emph{bounded topology} $\tau_\I$  is the finest topology on $\I$ in which all bounded $\tau$-convergent sequences converge. 
Recall that a set $X\subseteq \I$ is
\begin{itemize}
    \item \emph{bounded} if $\bigcup X\in\I$,
    \item \emph{unbounded} if it is not bounded,
    \item \emph{strongly unbounded} if every infinite subset of $X$ is unbounded, and
    \item \emph{weakly bounded} if every strongly unbounded subset of $X$ is finite or, equivalently, if every infinite subset of $X$ contains an infinite bounded subset.
\end{itemize}

\smallskip
A set $U\subseteq \I$
is \emph{$\tau_\I$-closed} if and only if $U\cap \mathcal P(I)$ is $\tau$-closed for every $I\in\I$.
It follows immediately from the definition that $\tau_\I$ is a separable, Hausdorff sequential topology. It is, moreover, homogeneous. Strongly unbounded sets are closed and discrete, while $\tau_\I$-convergent sequences are exactly weakly bounded $\tau$-convergent ones. Moreover, $K\subseteq \I$ is $\tau_\I$-compact if and only if it is $\tau$-compact and weakly bounded. 
For the easy proofs of these elementary facts  and more on the bounded topology consult \cite{bounded_top1}. 

Here we shall make two more simple but useful observations. The first one has to do with restrictions.

\begin{lema} \label{restriction-lemma}
	Let $\mathcal{I}$ be an ideal, $X\in\mathcal{I}^+$. Then $(\mathcal{I}\upharpoonright X,\tau_{\mathcal{I}\upharpoonright X})$ is a closed subspace of $(\mathcal{I},\tau_{\mathcal{I}})$. 
\end{lema}

\begin{proof}
	First note that $\forall A\in\mathcal{I}$, $\mathcal{P}(X)\cap\mathcal{P}(A)=\mathcal{P}(X\cap A)$ is closed in $\mathcal{P}(A)$. Now we wish to show that $\tau_\mathcal{I}\upharpoonright\mathcal{P}(X)=\tau_{\mathcal{I}\upharpoonright X}$, which follows from the following chain of implications:
	$U\in\tau_{\mathcal{I}\upharpoonright X}$ if and only if for any $I\in\mathcal{I}\upharpoonright X$ there is an open set in the Cantor topology $W_I$ such that  $U\cap\mathcal{P}(I)=W_I\cap\mathcal{P}(I)$ if and only if 
    for any 
	$J\in\mathcal{I}$ there is an open set in the Cantor topology $W_J$ such that $U\cap\mathcal{P}(J)\cap\mathcal{P}(X)=W_J\cap\mathcal{P}(J)\cap\mathcal{P}(X)
    $ if and only if $U\in\tau_{\mathcal{I}}\upharpoonright \mathcal{P}(X).
	$
\end{proof}

The second fact is that $\tau_\I$ has a local basis at $\varnothing$ consisting of \emph{hereditary} sets.

\begin{lema}\label{hereditary lemma}
   Given an ideal $\I$ on $\omega$, let $U\subseteq \mathcal{I}$ be a neighborhood of  $\varnothing$ in $\tau_I$. $$U'=\{A\in\I:B\subseteq A \Rightarrow B
\in U)\}$$ is also a neighborhood of $\varnothing$.
\end{lema}
\begin{proof}
    Toward a contradiction, assume that there is a sequence \( (a_n)_{n \in \omega} \subseteq U \setminus U' \) such that  \(a_{n} \xrightarrow{\tau_{\mathcal{I}}} \varnothing\). By the definition of $U'$, there is a sequence $(b_n)_{n\in \omega}$ such that for any $n\in \omega$, $b_n\subseteq a_n$ and $b_n\notin U$. 
As \(a_{n} \xrightarrow{\tau_{\mathcal{I}}} \varnothing\) there is a subsequence $(a_{n_k})_{k\in \omega}$ such that $\bigcup_{k\in \omega} a_{n_k}\in\mathcal{I}$. This implies \( b_{n_k} \to \varnothing \) and $\bigcup_{k\in \omega} b_{n_k}\in\mathcal{I}$ so \(b_{n_k} \xrightarrow{\tau_{\mathcal{I}}} \varnothing\). As $U$ is a neighborhood of $\varnothing$, $b_{n_k}\in U$ for all but finitely many $k$, which is a contradiction.
\end{proof}

\section{Basic facts and examples}

In this section, we collect some simple yet fundamental results and notions that will be used in what follows.

We will use one of Arkangel'skii's $\alpha_i$-properties. 
A point $x$ in a topological space $X$ is an \emph{$\alpha_2$-point}  if
for any countable family $\{A_n\}_{n\in \omega}$ of sequences converging to $x$ there is a sequence $A$ converging to $x$ such that for every $n\in \omega$, $A\cap A_n\neq \varnothing$. A Frechét space $X$ is an \emph{$\alpha_2$-space}  if every point $x\in X$ is an $\alpha_2$ point. Note that this is a  hereditary property. 

Before proceeding, recall that the \emph{Arens space} is defined as the strongest topology on $\omega^2+1$ finer than the order topology such that  $(n\cdot\omega)_{n\in \omega}$, and for any $n\in \omega$, $(n\cdot\omega +k)_{k\in \omega}$ are convergent sequences. Recall that a sequential space is Fréchet if and only if it does not contain a copy of the Arens space.

Part of the following result was obtained in \cite[Theorem 2.5]{bounded_top1}, we present a full proof for the sake of completeness.

\begin{teo}\label{alpha2 prop}
    Let $\mathcal{I}$ be an ideal. The following are equivalent:
    \begin{enumerate}
        \item $\mathcal I$ is a P-ideal.
        \item $\tau_\mathcal I$ is a Fréchet topology.

        \item $\tau_\mathcal I$ is a Fr\'echet and $\alpha_2$ topology.
    \end{enumerate}
\end{teo}

\begin{proof}

   $(1)\Rightarrow (3)$. Consider $(I_{n,m})_{n,m\in \omega}$, and $(I_{n})_{n\in \omega}$ such that $(I_n)_{n\in \omega}$ converges in the bounded topology to $I$  and  for any $n\in \omega$, $(I_{n,m})_{m\in \omega}$ converges in the bounded topology to $I_n$. By homogeneity, we may assume that $I=\varnothing$.
   
   Notice that $\{I_n^m:n\in \omega\}\cup\{I_n\}$ is compact in the bounded topology, so there is $A_m\in [\omega]^{\omega}$ such that $I_m=\bigcup_{n\in A_m}I_n^{m}\in \mathcal{I}$.
   Let $J\in \mathcal{I}$ be a pseudo-union of $\{I_m:m\in \omega\}$, let $B_m$ be a cofinite set of $A_m$ such that if $n\in B_m$, then $I_n^m\subseteq J$. Because the bounded topology coincides with the usual metric topology in $\mathcal{P}(J)$ we may find $X\in [\omega]^{\omega}$ and $g\in \omega^X$ such that $(I_{g(n),n})_{n\in X}$ converges to $\varnothing$.

   Consider now
   $(I_{n,m})_{n,m\in \omega}$, such that for any $m\in \omega$, $(I_{n,m})_{n\in \omega}$ converges to $\varnothing$. This time for any, $n\in \omega$, $\{I_{n,m}:m\in \omega\}\cup\{\varnothing\}$ is compact in the bounded topology, so there is $A_m\in [\omega]^{\omega}$ such that $I_m=\bigcup_{n\in A_m}I_{n,m}\in \mathcal{I}$. Let $J\in \mathcal{I}$ be a pseudo-union of $\{I_m:m\in \omega\}$, let $B_m$ be a cofinite set of $A_m$ such that if $n\in B_m$, then $I_{n,m}\subseteq J$. Because the bounded topology coincides with the usual metric topology in $\mathcal{P}(J)$ we may find a convergence sequence that witnesses that $\varnothing$ is an $\alpha_2$-point for the family $(I_{n,m})_{m\in \omega,n\in B_m}$.
   
$(3)\Rightarrow (2)$ is trivial.

$(2) \Rightarrow (1)$. Consider a $(I_n)_{n\in \omega}$ an increasing sequence of elements of $\mathcal I$. Define for any $n\in \omega$, $I'_n=I_n\setminus I_{n-1}$ ($I'_0=I_0$). Enumerate $I'_n=\{i_n(m):m\in \omega\}$. Define

$$J_{n,m}=\{i_0(n)\}\cup\{i_{j}(k):j\leq n,k\ge m\}.$$

   Notice that for any $n,m\in \omega$, $J_{n,m}\subseteq I_n$. Therefore, for any 
   $n\in \omega$, $J_{n,m}\to i_0(n)$. Furthermore, $\{i_0(n)\}\to \varnothing$. Since the space is Fréchet, there is $X\in[\omega]^{\omega}$ and $g\in\omega^ X$ such that the sequence $(I_{n,g(n)})_{n\in X}$ converges to $\varnothing$. We may further assume that the sequence is bounded by $J\in \mathcal I$. $I_0\cup J$ is a pseudo union of $(I_n)_{n\in \omega}$. To see this, fix $n\in \omega$. If $k\in X$ is such that $n\leq k$, then $I_n\subseteq^*I_0\cup J_{k,g(k)}\subseteq I_0\cup J$. 
\end{proof}

Recall that a map $f:X\to Y$ between topological spaces is sequentially continuous if the image of any convergent sequence is also convergent.

 Question 7.1 of \cite{bounded_top1} asks to characterize those ideals such that $(\mathcal I, \tau_\mathcal I)$ is a group topology. A useful observation in that direction is the following:

\begin{lema}\label{Sequential Operation}
    Let $\mathcal{I}$ be an ideal. $\triangle:\mathcal I^2\to \mathcal I$ is sequentially continuous with respect to the $\tau_{\mathcal I}$ topology.
\end{lema}
\begin{proof}
    Let $(I_n,J_n)_{n\in \omega}$ be a sequence that converges to $(I,J)$ in $\tau_\I\times \tau_\I$. Then its image under $\triangle$ converges in the usual topology. We need to check its image is also a weakly bounded set. Consider $L\in[\omega]^\omega$, 
 clearly $(I_n)_{n\in L}$ converges to $I$, so there is $M\in [L]^{\omega}$ such that $\bigcup_{n\in M}I_n\in\mathcal I$. Analogously,  there is $N\in [M]^{\omega}$ such that $\bigcup_{n\in N}J_n\in\mathcal I$. Therefore, $\bigcup_{n\in N}I_n\triangle J_n\in\mathcal I$.
\end{proof}

The following immediate corollary will be one of our basic tools. 

\begin{cor}\label{sequentiallity of square}
    Let $\mathcal{I}$ be an ideal. Consider $G\subseteq \mathcal I$ a subgroup of $(\mathcal I,\triangle)$ equipped with the subspace topology such that $G^2$ is sequential with the product topology $\tau_\I^2$, then $(G,\triangle, \tau_\I)$ is a topological group.
\end{cor}

We also have an easy criterion for regularity.

\begin{lema}\label{EasyRegularity}
    Let $\mathcal I$ be a P-ideal. $\tau_{\mathcal I}$ is regular if, and only, if for any $F\subseteq \mathcal I$ $\tau_I$-closed such that $\varnothing\notin F$ there exists a $\tau_{\mathcal{I}}$-open set $U\supseteq F$ such that for every sequence $(F_n)_{n\in\omega}\subseteq U\cap[\omega]^{<\omega}$ with $\min F_n>n$, we have $\bigcup F_n\in\mathcal{I}^+$.
\end{lema}
\begin{proof}
    Assume $\tau_{\mathcal I}$ is regular consider $F\subseteq \mathcal I$ as in the statement. Find $V,U$ disjoint $\tau_{\mathcal{I}}$-open sets such that $\varnothing\in V$ and $F\subseteq U$. Fix  $\{F_n:n\in\omega\}\subseteq U\cap[\omega]^{<\omega}$ with $\min F_n>n$. If $\bigcup F_n\in\mathcal{I}$, then the sequence converges in $\tau_I$ to $\varnothing$, but this is impossible since the sequence has empty intersection with $V$. Therefore $\bigcup F_n\in\mathcal{I}^+$

    For the reverse implication, assume that $\tau_{\mathcal I}$ is not regular. Using that $\tau_{\mathcal I}$ is homogeneous, we may assume that there is $F\subseteq \mathcal I$ closed such that $\varnothing\notin F$ and $F$ cannot be separated from $\varnothing$. Fix  a $\tau_I$-open set $U$ such that $F\subseteq U$. Using the density of  $[\omega]^{<\omega}$, find for any open neighborhood $V$  of $\varnothing$ an element $F_V\in [\omega]^{<\omega}\cap  V\cap U$. It is clear that the set $$\{F_V: V\text{ is a $\tau_I$-neighborhood of }\varnothing\}$$ accumulates at $\varnothing$. Since $\mathcal I$ is a P-ideal, it is Fréchet, so we can find a sequence $(V_n)_{n\in \omega}$ such that $(F_{V_n})_{n\in \omega}$ converges in the bounded topology to $\varnothing$. This means that for any $k\in \omega$ for all but finitely many $n\in \omega$, $F_{V_n}\cap n=\varnothing$. With this last observation we can refine the sequence to find the desired sequence of finite sets.
\end{proof}

This is all that we need to prove the promised result for non-meager ideals.

\begin{teo}\label{Nonmeager P ideals}
Let $\mathcal{I}$ be a non-meager ideal. The following are equivalent:
\begin{enumerate}
\item $\tau_\mathcal I=\tau$.
    \item $\tau_\mathcal{I}$ is metrizable.
    \item $\mathcal I^2$ with the product topology is sequential.
    \item $(\tau_\mathcal{I}, \triangle)$ is a topological group.
    \item $\tau_\mathcal{I}$ is  zero-dimensional.
    \item $\tau_\mathcal{I}$ is regular.
    \item $\mathcal{I}$ is a P-ideal.
\end{enumerate}
\end{teo}

\begin{proof}

$1) \Rightarrow 2)$ This is trivial, because the Cantor topology is metrizable.

$2) \Rightarrow 3)$ Since $\tau_\mathcal{I}$ is metrizable, so is $\tau_\mathcal{I}^2$. Hence, it is sequential.

$3) \Rightarrow 4)$ Follows from Proposition \ref{sequentiallity of square}.

$4) \Rightarrow 6)$ Every $T_1$ topological group is regular.

$6) \Rightarrow 7)$ Assume that $\mathcal{I}$ is not a P-ideal and let $\{I_n : n \in \omega\} \subseteq \mathcal{I}$ be disjoint sets witnessing this. For each $n \in \omega$, define
\[
J_n = \bigcup_{m \leq n} I_m \setminus n.
\]
Notice that $\{ J_n \}_{n\in \omega}$ is strongly unbounded, and $ J_n  \to \varnothing$ point-wise. The latter fact is evident. For the former, if there exists an infinite $M$ such that $\bigcup_{n \in M} J_n \in \mathcal{I}$, then this union is a pseudo-union of $\{I_n : n \in \omega\}$.

So, $F=\{J_n:n\in \omega\}$ is closed and discrete. We claim that $F$ cannot be separated from $\varnothing$. Let $U \supseteq F$ with $U \in \tau_\mathcal{I}$. For each $n \in \omega$, there exists $a_n \in [J_n]^{<\omega} \cap U$. Define $n_0 = 0$ and $n_i = \max a_{i-1}$, by going to a subsequence (if necessary) we may assume that the sequence is disjoint and such that $\max a_i< \min a_{i+1}$. Let $P=\{ [n_i, n_{i+1}) : i \in \omega \}$ be the corresponding partition of $\omega$ into consecutive intervals. Since $\mathcal{I}$ is non-meager, there is  $M \in [\omega]^\omega$ such that $\bigcup_{j \in M} [n_j, n_{j+1}) \in \mathcal{I}$, which implies that $\{a_i:i\in M\}$ is bounded. Therefore, $(a_{n_j})_{j\in M}$ converges to $\varnothing$ in $\tau_\mathcal I$. This established the claim, since it shows that $\varnothing$ is in the closure of $U$. 

$7) \Rightarrow 1)$ This follows from the fact that $\mathcal{I}$ is a non-meager P-ideal by \cite[Theorem 2.6]{HRUSAK2014193}.

$5) \Rightarrow 6)$ Any zero-dimensional space is regular.

$1) \Rightarrow 5)$ The topology $\tau$ is zero-dimensional and this property is hereditary.
\end{proof}

Now for our pathological object. 

\begin{defi}

We say $\mathcal T=(T_\alpha)_{\alpha<\omega_1}\subseteq [\omega]^{\omega}$ is a (pre-)\textit{tower} if it is $\subseteq^*$ increasing, that is, if for any $\alpha<\beta$ $T_\alpha\subseteq^*T_\beta$.
 A tower $\mathcal T=(T_\alpha)_{\alpha<\omega_1}$ is a Hausdorff tower if for each $\alpha<\omega_1$ and each $n\in \omega$, $\{\beta<\alpha:T_\beta\setminus T_\alpha\subseteq n\}$
is finite.
\end{defi}

    This definitions is clearly influenced by the classical notion of a Haussdorf gap. Recall that a family of infinite subsets of $\omega$  
	$
	\{ (A_\alpha,B_\alpha) : \alpha \in \omega_1 \} 
	$ is a \textit{Hausdorff gap} if:
	\begin{enumerate}
    \item $\forall \alpha < \omega_1, A_\alpha \cap B_\alpha= \varnothing$,
		\item $\forall \alpha < \beta<\omega_1, A_\alpha \subseteq^* A_\beta$,
		\item $\forall \alpha < \omega_1$ and $\forall n \in \omega$, the set $\{ \xi < \alpha : A_\alpha \cap B_\xi \subseteq n \}$ is finite.

    	\end{enumerate}

Hausdorff towers  are our main source of counterexamples, mostly due to the following observation. (see \cite{Hausdorfftowers}, where a slightly different notion is defined and studied)

\begin{teo}\label{Hausdorffbasic}
    Let $\{A_\alpha\in [\omega]^{\omega}:\alpha<\omega_1\}$ be a Hausdorff tower and $\mathcal{I}$ the ideal generated by it. Then $\{A_\alpha:\alpha<\omega_1\}$ is an strongly unbounded set. Furthermore, $(\mathcal{I},\tau_{\mathcal I})$ is Fréchet but not metrizable.
\end{teo}

\begin{proof}

 To see that $\{A_\alpha:\alpha<\omega_1\}$ is strongly unbounded, consider $(\alpha_n)_{n\in \omega}$ an increasing sequence of ordinals in $\omega_1$. Let $A=\bigcup_{n\in \omega} A_{\alpha_n}$, assume $A\in \mathcal{I}$, so there is $\alpha<\omega_1$ such that $I\subseteq^*A_\alpha$ and $\alpha_n<\alpha$ for any $n\in \omega$. Pick $m\in \omega$ such that $I\setminus m \subseteq A$, then for any $n\in \omega$, $A_{\alpha_n}\setminus m\subseteq A_\alpha$ which is a contradiction. As strongly unbounded sets are closed and discrete,  $\mathcal I$ has an uncountable discrete subset. As the topology is separable, it cannot be metrizable.

    The ideal generated by the tower is $\mathcal{I}=\{I\subseteq\omega:\exists \,\alpha<\omega_1(I\subseteq^*A_\alpha)\}$. This is clearly a P-ideal: given $(I_n)_{n\in \omega}\subseteq I$ there are $\alpha_n$ such that $I_n\subseteq^* A_{\alpha_n}$, so if $\alpha=\bigcup_{n\in \omega} {\alpha_n}$ then for any $n\in\omega$, $I_n\subseteq^*A_{\alpha_n}\subseteq^*A_\alpha$. Therefore, $\tau_\mathcal I$ es Fréchet.
\end{proof}

\textbf{Remark.} Notice that a consequence of the last two theorems is that Hausdorff towers generate meager ideals, something that is not evident on first inspection.

\section{Metrizability}

In this section, we study metrizability of the bounded topology.
It turns out that metrizability is equivalent with the existence of a lower semi-continuous submeasure closely tied to the ideal. 

Recall that $\varphi:\mathcal P(\omega)\to [0,\infty]$ is a \textit{submeasure} if $\varphi(\varnothing)=0$, and for any $A,B\subseteq \omega$, $\varphi(A\cup B)\leq \varphi(A)+\varphi(B)$, furthermore if $A\subseteq B$, then $\varphi(A)\leq \varphi(B)$. We further assume that for any $F\in[\omega]^{<\omega}$, $\varphi(F)<\infty$. The submeasure is \textit{lower semi-countinuous (lscsm)} if for any $A\subseteq \omega$, $\varphi(A)=\sup\{\varphi(F):F\in[A]^{<\omega}\}$.

Given a submeasure $\varphi$, the exhaustive ideal associated with it is

$$\text{Exh}(\varphi)=\{A\subseteq \omega:\lim_{n\in \omega}\varphi(A\setminus n)=0\}.$$

Given a lscsm $\varphi$ define a metric $d_\varphi$ on $\text{Exh}(\varphi)$ by $d_\varphi(A,B)=\varphi(A\triangle B)$. We say that $\varphi$ is \emph{compatible} with $\tau_\I$ if $\I\subseteq \text{Exh}(\varphi)$, and $d_\varphi$ induces the topology $\tau_\I$.

It is an immediate corollary of Lemma \ref{restriction-lemma} that the operation of restricting to a positive set preserves metrizability.

\begin{pro}
	Let $\mathcal{I}$ be an ideal and $X\in\mathcal{I}^+$. If $(\mathcal I,\tau_{\mathcal{I}})$ is a metrizable space, then $(\mathcal I_X,\tau_{\mathcal{I}\upharpoonright X})$ is metrizable.
\end{pro}

Given an ideal $\mathcal I$ define $$\mathcal{H}(\mathcal I)=\{A\subseteq \omega: \mathcal I\restriction{A} \text{ is non-meager in } \mathcal P(A)\}.$$

Notice that $\mathcal{H}(\mathcal I)$ is also an ideal and that $\mathcal I\subseteq \mathcal H(\mathcal I)$. We will show that $\mathcal H(\mathcal I)$ is, in a sense that we will shortly explain, the completion of $\mathcal I$.

\smallskip

%\begin{pro}
%    Let $\mathcal I$ be an ideal. $\mathcal I= \mathcal H(\mathcal I)$ if, and only if, for any $X\in \mathcal I^+$ $\mathcal I\lvert_X$ is nonmeager.
%\end{pro}

\begin{lema}
    Let $\mathcal I$ be an ideal such that there is a lscsm  $\varphi$ compatible with $\tau_\mathcal I$. Then 
    $$\mathcal H(\mathcal I)=\{A\subseteq \omega: (A\cap n)_{n\in \omega} \text{ is $d_\varphi$-Cauchy}\},$$ 
    that is $(\mathcal H(\mathcal I),d_\varphi)$
    is the metric completion of $(\mathcal I, d_\varphi)$. Furthermore, $\tau_{\mathcal I}=\tau_{\mathcal H(\mathcal I)}\restriction{\mathcal I}$.
\end{lema}

\begin{proof}

Let $A\subseteq \omega$ be such that $(A\cap n)_{n\in \omega}$ is $d_\varphi$-Cauchy. Let $\{P_n\}_{n\in\omega}$ be any partition of $A$ into finite sets.
Find $(k_n)_{n\in \omega}$ an increasing sequence such that $\forall n\in\omega\exists m_n\in\omega$ with
$P_{m_n}\subseteq A\cap[k_n,k_{n+1})$. 
Note that 
$$d_\varphi(\varnothing,P_{m_n})\leq d_\varphi(\varnothing,A\cap[k_n,k_{n+1}))=$$
$$=d_\varphi(\varnothing,(A\cap k_n)\triangle(A\cap k_{n+1}))=d_\varphi(A\cap k_n, A\cap k_{n+1}).$$ 

Hence, if $(A\cap k_n)_{n\in \omega}$ is Cauchy, then $P_{m_n}\xrightarrow{\tau_{\mathcal{I}}} \varnothing$. This implies that there is $M\in[\omega]^\omega$ such that $\bigcup_{i\in M}P_{m_i}\in\mathcal{I}$, which implies
$\{P_n\}_{n\in\omega}$ is not a Talagrand partition. Therefore $A\in \mathcal H(\mathcal I)$. For the reverse inclusion pick $A\subseteq \omega$ such that $(A\cap n)_{n\in \omega}$ is not Cauchy. Find $\epsilon>0$ and $(n_k)_{k\in \omega}$ such that for any $k<k'\in M$, $\varphi(A\cap [n_k,n_{k'}))>\epsilon$. Then $\{A\cap [n_k,n_{k+1})\}_{k\in \omega}$ defines a Talagrand partition for $A$. Therefore $A\notin \mathcal H(\mathcal I)$.

For the final statement. Since $\mathcal I\subseteq \mathcal H(\mathcal I)$, it is clear that $ \tau_{\mathcal I}\subseteq \tau_{\mathcal H(\mathcal I)}\restriction{\mathcal I}$. For the other inclusion, pick a sequence $(I_n)_{n\in \omega}\subseteq \mathcal I$ that converges in  $\tau_{\mathcal H(\mathcal I)}$ to $\varnothing$. We will show this sequence is weakly bounded in $\mathcal I$. Since $\mathcal I$ is metrizable, it is a P-ideal, so there is $I\in \mathcal I$ such that for any $n\in \omega$, $I\setminus I_n=F_n$ is finite. Since $(I_n)_{n\in \omega}$ converges in $\tau_{\mathcal H(\mathcal I)}$ there is $J\in \mathcal H(\mathcal I)$ and $M\in[\omega]^{\omega}$ such that $\bigcup_{n\in M}F_n\subseteq \bigcup_{n\in M}I_n\subseteq J$. Now find an interval partition $\{P_k\}_{k\in \omega} $ of $J$ such that for any $n\in M$ there is $k_n\in \omega$ such that $F_n\subseteq P_{k_n}$. Since $J\in \mathcal H(\mathcal I)$ there is $I'\in \mathcal I$ and $N\in[M]^{\omega}$ such that $\bigcup_{n\in N}F_n\subseteq  I'$, then $\bigcup_{n\in N}I_n\subseteq I\cup I'$.
\end{proof}

The following is the main result of this section, its proof is sketched in \cite{Stevo}, we present a detailed proof.

\begin{teo}\label{Metrizability teo}
    Let $\mathcal I$ be a P-ideal. $\tau_\mathcal I$ es metrizable if, and only if, there exists a lscsm $\varphi$ compatible with $\tau_\mathcal I$  such that $\mathcal H(\mathcal I)=\Exh(\varphi)$.
\end{teo}

\begin{proof}
Only the direct implication is nontrivial. 
Let $\mathcal I$ be an ideal such that $\tau_{\mathcal I}$ is metrizable. Since $\mathcal I$ is metrizable its square is also metrizable hence sequential. By corollary \ref{sequentiallity of square} $\mathcal I$ is a topological group. Using lemma \ref{hereditary lemma} and the continuity of $\triangle$ we can find a local basis of $\varnothing$, $(U_n)_{n\in\omega}$ such that
\begin{enumerate}
    \item[(i)] $U_0=\mathcal I$,
 \item[(ii)] $U_n$ is hereditary,
 \item[(iii)] $\{F\cup F':F,F'\in U_{n+1}\}\subseteq U_n$, and
     \item[(iv)] $\overline U_{n+1}\subseteq U_n$.
\end{enumerate}

What follows is inspired by the classical proof of the Birkoff-Kakutani metrization theorem (as is also done in \cite{SOLECKI199951}). Consider $G=[\omega]^{<\omega}\subseteq \I$. For any $F\in G$, let $\psi(F)=\inf\{2^{-n}:F\in U_n\}$. We claim for any $F_0,\dots,F_m\in G$, $$\psi(\bigcup_{i\leq m} F_i)\le2\sum_{i\leq m}\psi(F_i).$$
 Notice the case for $m=2$ follows from (iii), while the case for general $m$ follows by induction.
Now, for $F\in G$, let $\psi'(F)=\inf\{\sum_{i\leq m}\psi(F_i):F_i\in G\land F\subseteq \bigcup_{i\leq m}F_i\}$. Then
\begin{enumerate}
\item $\forall F\in G$, $0\leq\psi'(F)$,
    \item $\forall F,F'\in G, \text{if } F\subseteq F'\text{ then }\psi'(F)\leq \psi(F')$,
    \item $\forall F,F'\in G,\psi(F\cup F')\leq \psi(F)+\psi(F'),$ and
    \item $\forall F\in G$, $\psi(F)\leq 2\psi'(F)\leq 2\psi(F)\leq 2$, so $\psi'(F)=0$ if and only if $F=\varnothing$.
\end{enumerate}

(1) is straight forward, while (2) follows from (ii), and (3) from (iii). (4) follows from the previous claim.

Finally, for any $X\subseteq \omega$, let $$\varphi(X)=\sup\{\psi'(X\cap n):n\in \omega\}.$$
The previous paragraph shows $\varphi$ is a submeasure, the definition ensures it is lscsm. 

Now for compatibility. For $r> 0$ denote $B^\varphi_r=\{A\in \mathcal I:\varphi(A)<r\}$.
If $U\subseteq \mathcal I$ is neighborhood of $\varnothing$, then there is $n\in \omega$ such that $\overline U_n\subseteq U$, then we claim $B^\varphi_{2^{-n}}\subseteq U$. Otherwise, we may find $A\notin U$ such that $\varphi(A)\leq 2^{-n}$. Since $A$ is in the closure in the bounded topology of $[A]^{<\omega}$ and $A\notin \overline U_n$, there is  $F\in [A]^{<\omega}$ such that $F\notin \overline U_n$. Since $\varphi(A)\leq 2^{-n}$, we get that $\varphi(F)\leq 2^{-n}$ but $F\notin \overline U_n$, a contradiction. This shows the topology induced by $\varphi$ es finer than $\tau_\mathcal I$.

For the other inclusion, fix $\epsilon>0$, find $n\in \omega$ such that $2^{-n}<\epsilon$. Then $U_{n+1}\subseteq B^{\varphi}_{\epsilon}$, for if $A\in U_{n+1}$, then for any $F\in [A]^{<\omega}$, $\varphi(F)<2^{-n-1}$, so $A\in B^{\varphi}_{2^{-n}}\subseteq B^{\varphi}_{\epsilon}$. The previous lemma establishes the missing statement.
\end{proof}

We will present several consequences of the previous result.

In what follows we will use standard notation for games and trees. Recall that given a set $X$ and for a tree $T\subseteq X^{<\omega}$ the set of branches of the tree is $$[T]=\{f\in X^\omega: \forall n\in \omega, f\restriction n\in T\}$$ and for any $t\in T$, suc$_T(t)=\{x\in X: t^\frown x\in T\}$. 

In what follows we will use the \emph{open-point} game defined by Gruenhage \cite{GRUENHAGE1976339}. Denote by $\mathcal{N}(\varnothing)$ the system of neighborhoods of $\varnothing$ for the topology $\tau_\mathcal I$ in $[\omega]^{<\omega}$.
Given an ideal $\mathcal I$, the game $G(\tau_\mathcal{I}\upharpoonright[\omega]^{<\omega})$ played in the space $([\omega]^{<\omega},\tau_\mathcal I)$ proceeds as follows. :

\medskip

\begin{tabular}{cccccccccc}
%& & & & & & & & & \\
\multicolumn{1}{c|}{$I$} &$U_0\in \mathcal{N}(\varnothing)$ & &$U_1\in \mathcal{N}(\varnothing)$ & &\ldots & & & & \\\hline
\multicolumn{1}{c|}{$II$}& &$a_{0}\in U_{0}$& &$a_{1}\in U_{1}$& &\ldots & & & \\
\end{tabular}

	Player I wins if $ a_n \xrightarrow{\tau_{\mathcal{I}}} \varnothing$, otherwise Player II wins.

    \smallskip

The following observation is due to Gruenhage \cite{GRUENHAGE1976339}. We give a brief sketch of the, by now standard, proof.

\begin{lema} \label{strategy for II}Given an ideal $\mathcal I$, 
	player I has a winning strategy if and only if $([\omega]^{<\omega},\tau_\mathcal I)$ is a first-countable space.
\end{lema}

\begin{proof}
	Suppose that there exists a countable (decreasing) base around  \(\varnothing\). The winning strategy for player I is to play each element of the base.
    
    Now, assume that I has a winning strategy. Then there is a tree \(T\subseteq([\omega]^{<\omega})^{<\omega} \) such that $ \forall t\in T(succ_T(t)\in\mathcal{N}(\varnothing)) $ and \(\forall f\in[T](f\rightarrow\varnothing) \). Then  $ \{succ_T(t) : t\in T\}$ is a countable base around \(\varnothing\).
\end{proof}	

\begin{lema} Given an ideal $\mathcal I$, player II has a winning strategy if and only if $\I$ is not a P-ideal.
\end{lema}

\begin{proof}
If $\mathcal I$ is not a P-ideal then $\varnothing$ is a not a Frechét point of $(\omega,\tau_\mathcal I\restriction{[\omega]^{<\omega}})$. Let $B\subseteq [\omega]^{<\omega}$ be such that $\varnothing\in \overline B$ but there is no sequence in $B$ converging to $\varnothing$. We define a strategy for II in the following way. Assume at stage $n$, I plays $U_n$, then player II responds with $a_n\in U_n\cap B$. It is obviously a winning strategy.

Suppose now that II has a winning strategy . Then there is a tree $T\subseteq ([\omega]^{<\omega})^{<\omega}$ such that  $\forall t\in T$, $succ_T(t)\xrightarrow{\tau_{\mathcal{I}}} \varnothing$ and $\forall f\in[T](f \not\xrightarrow{\tau_{\mathcal{I}}} \varnothing)$. Thus, $
\mathcal{C} = \{\mathrm{suc}_T(t) : t \in T\}
$
is a countable family witnessing that $[\omega]^{<\omega}$ is not $\alpha_2$. By \ref{alpha2 prop}  $\mathcal{I}$  is not a P-ideal.
\end{proof}

\begin{lema}
    Let $\mathcal I$ be an analytic ideal. The game $G(\tau_\mathcal{I}\upharpoonright[\omega]^{<\omega})$ is determined.
\end{lema}
\begin{proof}
The proof goes by cases. 

\smallskip

\textbf{Case 1.} \textit{$\tau_\mathcal{I}\upharpoonright[\omega]^{<\omega}$ is not a Fréchet and $\alpha_2$ space.}

Since both properties are hereditary, then $\mathcal I$ with the bounded topology cannot have both properties. By Theorem \ref{alpha2 prop}
$\mathcal I$ is not a P-ideal so II has a winning strategy.

\smallskip

\textbf{Case 2.} \textit{
$\tau_\mathcal{I}\upharpoonright{[\omega]^{<\omega}}$ is a Fréchet and $\alpha_2$-space.}

Let $\mathcal J$ be the $\sigma$-ideal on $\mathcal P([\omega]^{<\omega})$ $\sigma$-generated by  $$\{\mathcal P(A):A\subseteq [\omega]^{<\omega}\land\varnothing\notin \text{int}(A\cup \{\varnothing\})\}.$$ Consider 
$$\mathcal C=\{C\subseteq [\omega]^{<\omega}: C \xrightarrow{\tau_{\mathcal{I}}} \varnothing\land \bigcup C\in \mathcal I\}$$ 

Since $\mathcal I$ is an analytic ideal, $\mathcal C$ is an analytic set. Therefore, $\mathcal C'=\mathcal C \cup [[\omega]^{<\omega}]^{<\omega}$ is an analytic and hereditary family. By the main result of \cite{solecki-CCP} any analytic set has the CCP. Therefore, we may apply \cite[Corollary 13]{OsvaldoJareb} to the family $\mathcal C'$. In this context this results claims that either $\mathcal C'\in \mathcal J$ or  there is a tree $T\subseteq ([\omega]^{<\omega})^{<\omega}$ such that 

\begin{enumerate}
    \item For any $t\in T$ there is a $G_\delta$ set, $C_t\subseteq [\omega]^{<\omega}$ such that $C_t\notin \mathcal J$ and $\text{succ}(t)=\bigcup C_t$.

    \item For every $x\in [T]$, $\text{Im} (x)\in \mathcal C'$.
\end{enumerate}

We claim $\mathcal C\notin \mathcal J.$
Consider $(A_n)_{n\in \omega}$  a disjoint sequence such that for any $n\in \omega$, $\varnothing\notin \text{int}(A_n\cup\{\varnothing\})$.
Then for every $n\in \omega$, $\varnothing\in \overline{({A_n\cup\{\varnothing\})^{c}}}$.
Since $\varnothing$ is a Frechét point, we can find a bounded sequence $(x^n_m)_{m\in \omega}\subseteq (A_n\cup \{\varnothing\})^c$ that converges to $\varnothing$.
Due to the fact that $\varnothing$ is an $\alpha_2$-point, there is a sequence $(x_m)_{m\in \omega}$ that converges in the bounded topology, to $\varnothing$ such that for any $n$ there are $m,m'\in \omega$ such that $x_m=x^n_{m'}$. By refining this sequence if necessary we may assume it is bounded. Then the set $C=\{x_m:m\in \omega\}$ is such that for any $n\in \omega$, $C\nsubseteq A_n$. Therefore, for any $n\in \omega$, $C\notin \mathcal P(A_n)$, so $C\notin \bigcup_{n\in \omega}\mathcal P(A_n)$.

 It follows that $C'\notin \mathcal J$, so there is a tree $T$ with the previously stated properties. Notice for any $t\in T$, $\varnothing\in \text{int}(\text{suc}_T(t)\cup\{\varnothing\})$. Otherwise there is $t\in T$ such that $\mathcal P(\text{suc}_T(t)\cup\{\varnothing\})\in \mathcal J$. Since $C_t\subseteq \text{succ}(t)\cup\{\varnothing\}$, then $C_t\in \mathcal J$, which is impossible.

To finish the proof notice $T$ induces a strategy for I. If II has played $a_0,\dots, a_n$. Let $B\subseteq n$ be such that if $i\in B$, then $a_i\neq \varnothing$. Then consider $t=(a_0,\dots,a_n)$. I plays $U_{n+1}=\text{int}(\text{succ}(t)\cup\{\varnothing\})\setminus \{a_i:i\in B\}$. By the previous observation this is a legal play, the second property of the tree implies this is a winning strategy for player I.
\end{proof}

The previous lemmata are enough to prove the, by now, classical result of Solecki.

\begin{teo}[Solecki, \cite{SOLECKI199951}]
    Let $\mathcal I$ be an analytic P-ideal, then there exists $\varphi$ a lscsm such that $\mathcal I=\Exh(\varphi)$.
\end{teo}

\begin{proof}

The key observation is that it is enough to show that $([\omega]^{<\omega}, \tau_\mathcal I)$ has a countable local basis at $\varnothing$. If so its square is sequential, so it is a topological group with a countable base, by Birkhoff-Kakutani's Theorem it is metrizable, so Theorem \ref{Metrizability teo} establishes the conclusion.

Since $\mathcal I$ is analytic, the game $G(\tau_\mathcal{I}\upharpoonright[\omega]^{<\omega})$ is determined. Because $\mathcal I$ is a P-ideal, II cannot have a winning strategy and so, $\varnothing$ has a countable base $(U_n)_{n\in\omega}$ in $([\omega]^{<\omega},\tau_\mathcal I)$.
\end{proof}

What follows is a consistency method for constructing metrizable ideals that are not analytic. As it is still an open question whether there are non-meager P-ideals in {\sf ZFC} (see \cite{just-et-al}), this is all we can hope for.

	Let $\mathbb{P}$ be a forcing notion. We say that 
	$\mathbb{P}$ \textit{preserves category} if $\forall X\subseteq\omega^\omega$ non-meager set, it follows that $\mathbb{P}\Vdash\text{``}X\text{ is non-meager}\text{''}$. Let $V\subseteq W$ be transitive models of {\sf ZFC}. Let $\mathcal{J}\in V$ be an ideal. Define $\mathcal{J}^ V$ as the ideal generated by $\mathcal{J}$ in $W$.

\begin{lema}
	Let $\mathcal{J}$ be an ideal and $\mathbb{P}$ be a forcing that preserves category. Let $G\subseteq\mathbb{P}$ be a generic filter. Then
	\[
	\mathcal{H}(\mathcal{J}^ V)^{V[G]}\cap V=\mathcal{H}(\mathcal{J}).
	\]
\end{lema}
\begin{proof}
	Let $A\in\mathcal{H}(\mathcal{J})$. Then $\mathcal{J}\upharpoonright A$ is not meager. Since $\mathbb{P}$ preserves category, it follow that $A\in\mathcal{H}(\mathcal{J}^{V})^{V[G]}$.
	Let $A\in	\mathcal{H}(\mathcal{J}^{V})^{V[G]}\cap V$, that is $V[G]\models\mathcal{J}^{V}\upharpoonright A$ is nonmeager and let us show that $V\models\mathcal{J}\upharpoonright A$ is not meager.
	
	Let $\mathcal{P}=\{P_n:n\in\omega\}$ be a partition of $A$ in finite sets. Since $V[G]\models\mathcal{J}^{V}\upharpoonright A$ is not meager there exist $M\in[\omega]^\omega$ such that $\bigcup_{n\in M}P_n\in\mathcal{J}^{V}$. Thus, there exists $B\in\mathcal{J}\cap V$ such that $\bigcup_{n\in M}P_n\subseteq B$.
\end{proof}

\begin{pro}
	Let $\mathcal{J}$ be a metrizable P-ideal, $\mathbb{P}$ a proper forcing that preserves category, and $G\subseteq \mathbb P$ be a generic filter. Then $ V[G]\models\text{``}\mathcal{J}^{V}\text{ is metrizable}\text{''}$.
\end{pro}
\begin{proof}
	  $\mathbb{P}$ is proper, hence $ V[G]\models\text{``}\mathcal{J}^{V}\text{ is a P-ideal}\text{''}$. Since $V\models\text{``}\mathcal{J}$ is metrizable", by Theorem \ref{Metrizability teo} $V\models\text{``}\mathcal{H}(\mathcal{J})"$ is an analytic P-ideal. Let $\varphi$ be a lower semicontinuous submeasure such that $V\models\text{``}\mathcal{H}(\mathcal{J})=\Exh(\varphi)"$. Consider $\mathcal{I}$ such that $V[G]\models\text{``}\mathcal{I}=\Exh(\varphi)"$, note that $\mathcal{I}$ is an analytic P-ideal.
\setcounter{claim}{0} % Reiniciar numeración de Claims dentro de esta prueba

\medskip

\begin{claimproof}
	$V[G]\models\text{``}\mathcal{H}(\mathcal{J}^{V})=\mathcal{I}"$.
\end{claimproof}

\begin{proof}
	Since $\mathcal{J}^{V}\subseteq(\mathcal{H}(\mathcal{J}))^{V}\subseteq\mathcal{H}(\mathcal{J}^{V})\subseteq\mathcal{I}$, where the last inclusion follows from the fact that for any ideal $\mathcal J'$ if $\mathcal J'\subseteq \Exh(\varphi)$, then $\mathcal H(\mathcal J')\subseteq \Exh(\varphi)$.
    
    We just need to show that $\mathcal{I}\subseteq\mathcal{H}(\mathcal{J}^{V})$. Let $X$ be an infinite element of $\mathcal{I}$ and let $\mathcal{P}=\{P_n:n\in\omega\}$ be an interval partition of $X$. Define a tree $T\subseteq([\omega]^{<\omega})^{<\omega}$ such that
	\begin{itemize}
		\item[(1)] $\varnothing\in T$,
		\item[(2)] If $s=(s_0,...,s_n)\in T$, then $$suc_T(s)=\Bigg\{t\in [\omega]^{<\omega}:max(s_n)<min(t)\wedge\varphi(t)<\dfrac{1}{n}\Bigg\}.$$
	\end{itemize}
Note that if $R\in[T]$, then $\bigcup R\in \Exh(\varphi)$, $T\simeq\omega^{<\omega}$ and $T\in V$. Let  for $n\in\omega$:
\[
N_n=\{R\in[T]:\abs{\text{Im}(R)\cap\mathcal{P}}\leq n\}
\]
Notice $N_n$ is closed and nowhere dense. The fact that it is closed is trivial, to see it is nowhere dense fix any $t\in ([\omega]^{<\omega})^{<\omega}$, find $k\in \omega$ such $t(n)<\min(P_k)$. Let $s= t^\frown P_k^\frown\dots^\frown P_{k+n}$. Then for any $R\in [T]$ such that $s\subseteq R$, $R\notin N_n$. Therefore, $ [T]\setminus\bigcup_{n\in \omega} N_n$ is non meager, since the forcing is category preserving, $[T]\cap V\setminus\bigcup_{n\in\omega}N_n\neq\varnothing$. Let $R$ witness it, and $A=\bigcup R$. Then:
\begin{itemize}
	\item $A\in V$,
	\item $V\models\text{``} A\in \Exh(\varphi)=\mathcal{H}(\mathcal{J})"$,
	\item $\exists M\in[\omega]^\omega(\bigcup_{n\in M}P_n\subseteq A)$.
\end{itemize}
Let $B=\bigcup_{n\in M}P_n$.
Since $B\in\mathcal{H}(\mathcal J)\subseteq\mathcal{H}(\mathcal J^V)^{V[G]}$, $B\cap X\in\mathcal{H}(\mathcal{J}^V)^{V[G]}$. So $V[G]\models\text{``} \exists N\in[M]^\omega( \bigcup_{n\in N}P_n\in \mathcal J)"$. This shows there are no Talagran partitions of $\mathcal J^V\restriction X$, therefore $X\in \mathcal H(\mathcal J^V)$ and finishes the proof of the claim.
\end{proof}

By Theorem \ref{Metrizability teo}, $V[G]\models \mathcal J^V$ is metrizable.
\end{proof}

A particular instance of the previous proposition gives a complicated consistent example (or class thereof) of a metrizable P-ideal. Consider the \emph{summable} ideal 
$$\I_{\frac{1}{n}}=\left\{ A\subseteq \omega: \sum_{n\in A} \frac{1}{n+1}<\infty\right\}$$ 

both in a ground model $ V$ and in a single Cohen real extension $V[G]$. Then $\I_{\frac{1}{n}}^ V$ in $ V[G]$ is a metrizable ideal, and $\mathcal H (\I_{\frac{1}{n}}^ V) = \I_{\frac{1}{n}}^{ V[G]}$. In particular, the ``old" summable ideal restricted to any ``new" summable set is a non-meager P-ideal in $ V[G]$.

\smallskip

Recall that given a family $\mathcal C\subseteq \mathcal P(\omega)$, $\mathcal C^{\perp}=\{A\subseteq \omega: \forall C\in \mathcal C \abs{A\cap C}<\omega\}$.

Given an ideal $\mathcal{I}$  on $\omega$, let
	$$
	\mathcal{C}_0(\mathcal{I}) = \left\{ A \subseteq [\omega]^{<\omega} : A \rightarrow \varnothing \wedge \bigcup A \in \mathcal{I} \right\}.
	$$

	A \emph{quasi-Hausdorff gap} in $\mathcal{C}_0(\mathcal{I})$ is 
	\(
	\{ (A_\alpha,B_\alpha) : \alpha \in \omega_1 \} \subseteq\mathcal{C}_0(\mathcal{I}) \times \mathcal{C}_0(\mathcal{I})^\perp
	\)
	such that:
	\begin{enumerate}
		\item $\alpha < \beta \Rightarrow A_\alpha \subseteq^* A_\beta$,
		\item For all $\alpha < \omega_1$ and $n \in \omega$, the set $\{ \xi < \alpha : A_\alpha \cap B_\xi \subseteq\mathcal{P}(n) \}$ is finite.
	\end{enumerate}

\smallskip

In \cite[Theorem 1]{Stevo} Todor\v{c}evi\'c  presented a consistent characterization of metrizability  stating that assuming the P-ideal dichotomy {\sf PID}, 

\emph{$\tau_{\mathcal I}$ is metrizable if, and only, if  $\mathcal{C}_0(\mathcal{I})$ does not contain  quasi-Hausdorff gaps}.

\medskip

We shall now show that this is not a {\sf ZFC} characterization.

\smallskip

We will consider the natural forcing that adds a Hausdorff tower, see \cite{Hausdorfftowers}. 
Let $\mathbb{P}_H$ be the set of maps $p:F_p\times n_p\to \{0,1\}$ where $F_p\in [\omega_1]^{<\omega}$ and $n_p\in \omega$ ordered as follows:

$q \leq p$ if and only if:
\begin{enumerate}
	\item $p \subseteq q$.
	\item If $\alpha, \beta \in F_p$, $k \in [n_p,n_q)$ and $\alpha < \beta$ then $q(\alpha,k)=1 \Rightarrow q(\beta,k)=1$.
	\item If $\alpha \in F_q \setminus F_p$ and $\zeta \in F_p$, $\alpha<\zeta$, then there exists $k \in [n_p,n_q)$ such that  $q(\alpha, k)=1$ and $q(\zeta, k)=0$.
\end{enumerate}

	If $G \subseteq\mathbb{P}_H$ is a generic filter, in $V[G]$ define:
	$$
	T_\alpha = \{ i : \exists p \in G (p(\alpha,i)=1) \},\quad \mathcal T = ( T_\alpha)_{ \alpha \in \omega_1}$$
	Given $\gamma<\omega_1$ we define:
	\[
	\mathbb{P}_H \upharpoonright \gamma = \{ p \in \mathbb{P} : F_p \subseteq\gamma \}.
	\quad 
	p \upharpoonright \gamma = p \upharpoonright (F_p \cap \gamma) \times n_p.
	\]

Recall that given two forcing notions $\mathbb Q\subseteq \mathbb P$, $q\in \mathbb Q$ is a \textit{reduction} of $p\in \mathbb P$ if any $q'\in \mathbb Q$, $q'\leq q$ is compatible with $p$.

\begin{lema}\label{Lemma 4.13}
	Let $\gamma \in \omega_1$, $p \in \mathbb{P}_H$. Then $p \upharpoonright \gamma$ is a reduction of $p$ in $\mathbb{P}_H \upharpoonright \gamma$. In particular, $\mathbb{P}_H \upharpoonright \gamma$ is a regular suborder of $\mathbb{P}_H$.
\end{lema}

\begin{proof}
	Let $q \in \mathbb{P}_H \upharpoonright \gamma$ with $q \leq p \upharpoonright \gamma$. Let $\beta = \max(F_p \cap \gamma)$. We define a condition $r$ by:
	\begin{enumerate}
		\item $F_r = F_p \cup F_q$,
		\item $n_r = n_q + 1$,
		\item $p, q \subseteq r$,
		\item $\forall i \in [n_p,n_q), \forall \alpha \in F_p \setminus \gamma$ set $r(\alpha, i) = r(\beta,i)$ ($0$ if $F_p \cap \gamma = \varnothing$),
		\item At $n_q$ define:
		\begin{enumerate}
			\item $r(\alpha, n_q) = 0$ if $\alpha \leq \beta$ or $ \gamma\leq \alpha$. 
			\item $r(\alpha,n_q) = 1$ if $\beta<\alpha<\gamma$.
		\end{enumerate}
	\end{enumerate}
	We claim $r \leq p,q$. We will first show that $r\leq p$. To check the second condition of the order consider $i\in [n_p,n_q)$ and $\alpha,\alpha' \in F_p$, $\alpha<\alpha'$. If $\gamma<\alpha$, then $r(\alpha,i)=1$ implies $r(\alpha',i)=1$ since $r$ extends $q$ and $q\leq p\restriction \gamma$.  If $\gamma\le\alpha'$, $p(\alpha,i)=1$ implies $p(\beta,i)=1$ which implies $r(\alpha',i)=1$. Notice that $r(\alpha,n_q)=0=r(\alpha',n_p)$. To check the third condition pick $\alpha\in F_r\setminus F_p$ and $\zeta \in F_p$. Then $\beta<\alpha<\gamma$ and $\zeta\leq \alpha$ or $\gamma\leq\zeta$, so $r(\zeta,n_q)=0$ and $r(\alpha,n_q)=1$.

    We now show that $r\leq q$. To check the second condition, consider $\alpha,\alpha' \in F_q$, $\alpha<\alpha'$. Then $\alpha'<\gamma$, if $\alpha'\leq \beta$ then $r(\alpha,n_q)=0=r(\alpha',n_q)$, otherwise $r(\alpha',n_p)=1$.
    To check the third condition pick $\alpha\in F_r\setminus F_q$ and $\zeta \in F_q$ such that $\alpha<\zeta$. Then $\alpha<\gamma$, since $q\leq p\restriction\gamma$, there is $i\in [n_p,n_q)$ that witnesses this condition.
\end{proof}

\begin{lema}
	Let $p \in \mathbb{P}_H$ and $\gamma > \bigcup F_p$. Let $q \in \mathbb{P}_H$ such that $F_q = F_p \cup \{\gamma\}$, $n_q = n_p$, $p \subseteq q$ and $\forall m < n_q (q(\gamma,m)=1)$. Then $q \leq p$. Moreover, for all $\alpha \in F_p$:
	\[
	q \Vdash `` {T}_\alpha \cup n_p \subseteq {T}_\gamma ".
	\]
\end{lema}
\begin{proof}
    Let us check that $q \leq p$. The first and second conditions of the order are trivial. Notice that if $\alpha\in F_q\setminus F_q$ and $\zeta \in F_p$, then $\alpha=\gamma$, so $\zeta<\alpha$. Therefore, the third condition is also trivial.

    Finally, notice for any $i<n_p$, $q(\gamma,i)=1$. Therefore, $q\Vdash ``n_p\subseteq T_\gamma"$. Furthermore, if $r\leq q$, then for any $\alpha\in F_q$, and $i\in [n_q,n_r)$, $r(\alpha,i)=1$ implies $r(\gamma,i)=1$. Therefore $q\Vdash ``T_\alpha\setminus n_p\subseteq  T_\gamma"$.
\end{proof}

\begin{teo}
	$\mathbb{P}_H$ forces that $\mathcal{C}_0({\mathcal{T}})$ does not contain a quasi-Hausdorff gap.
\end{teo}

\begin{proof}
	Suppose that there exists $v \in \mathbb{P}_H$ forcing that 
	\(
	\{(\dot{A}_\alpha,\dot{B}_\alpha) : \alpha \in \omega_1\} \subseteq\mathcal{C}_0(\mathcal{T}) \times \mathcal{C}_0(\mathcal{T})^\perp
	\)
	is quasi-Hausdorff. We may assume $v \Vdash `` \varnothing \notin \dot{B}_\alpha "$ for each $\alpha$.  
	Fix $\alpha \in \omega_1$. We find $(\mathcal{M}_\alpha,\delta_\alpha,p_\alpha,n_\alpha,\beta_\alpha)$ as follows:  
	Let $p \leq v$ and $\eta \in \omega_1$ such that $p \Vdash `` \bigcup \dot{A}_\alpha \subseteq^* \dot{T}_\eta "$. In fact, by increasing $n_p$ if necessary we may assume that $p \Vdash `` \bigcup \dot{A}_\alpha \setminus n_p \subseteq \dot{T}_\eta "$. Consider a countable elementary submodel $\mathcal{M}_\alpha \subseteq V$  with the name of the gap, $p,\alpha,\eta \in \mathcal{M}_\alpha$ and let $\delta_\alpha = \bigcup\{\beta<\omega_1:\beta\subseteq M_\alpha\}$. We can find $p_\alpha: F_\alpha \times n_\alpha \to 2$ such that:
	\begin{enumerate}
		\item $p_\alpha \leq p$, and $0,\alpha, \delta_\alpha \in F_\alpha$,
		\item $p_\alpha \Vdash `` \bigcup \dot{A}_\alpha \subseteq {T}_{\delta_\alpha} "$, and
		\item $p_\alpha \Vdash ``  \dot{B}_\alpha \cap \mathcal{P}({T}_{\delta_\alpha} \setminus n_{p_\alpha}) = \varnothing "$.
	\end{enumerate}

It is trivial to extend $p$ to get the first property. For the second one it is enough to apply the previous lemma. For the final property, notice that if $p \Vdash ``\dot{B}_\alpha\in \mathcal C_0(\mathcal T)^{\perp}"$, then there is $m\in \omega$, $p\Vdash``\forall F\in \dot{B}_{\alpha}(m\in F)"$. So we may further extend the condition to get that $m\leq n_{p_\alpha}$.
    
	Set $\beta_\alpha = \bigcup F_\alpha \cap \delta_\alpha$ and $n_\alpha=n_{p_\alpha}$. Note that $\alpha \leq \beta_\alpha < \delta_\alpha$.
	
	\begin{claim}
		Let $\alpha< \omega_1$, $s \in [\omega]^{<\omega}$, $s \neq \varnothing$, $s \cap n_\alpha = \varnothing$ and $q \in \mathbb{P}$. Suppose:
		\begin{enumerate}
			\item $q \leq p_\alpha$,
			\item $s \subseteq n_q$,
			\item $q \Vdash `` s \in\dot{B}_\alpha "$.
		\end{enumerate}
		Then there exists $\eta \in F_q \setminus F_{p_\alpha}$, $\eta < \beta_\alpha$ such that 
		\[
		\forall i \in [n_\alpha,n_q) (q(\eta,i)=1 \Rightarrow( i \in s \vee q(\beta_\alpha,i)=1)).
		\]
		In particular:
		$q \Vdash `` {T}_\eta \setminus n_\alpha \subseteq {T}_{\beta_\alpha} \cup s "$.
	\end{claim}
\begin{proof}
	Assume otherwise. Define $\bar{q} = q \upharpoonright \delta_\alpha$. Then by Lemma \ref{Lemma 4.13} 
	\[
	\bar{q} \Vdash `` s \in\dot{B}_\alpha ".
	\]
	Define $r$ as follows:
	\begin{enumerate}
		\item $F_r = F_{\bar{q}} \cup F_{p_\alpha}$,
		\item $n_r = n_q + 1$,
		\item $p_\alpha, \bar{q} \subseteq r$,
		\item For $\gamma \in F_{p_\alpha} \setminus \delta_\alpha$ and $i \in [n_\alpha, n_q)$, set
		\[
		r(\gamma,i) = 1 \Longleftrightarrow (i \in s \vee q(\beta_\alpha,i)=1),
		\]
		\item For $\gamma \in F_{r}$. If $\gamma \in F_{\bar{q}} \setminus (\beta_\alpha+1)$, then $r(\gamma,n_q)=1$; otherwise, $r(\gamma,n_q)=0$.
	\end{enumerate}
	We claim that $r \leq \bar{q}, p_\alpha$. It is clear that $r \leq \bar{q}$. Also, $p_\alpha \subseteq r$ by construction and by the definition of $\beta_\alpha$ and condition (4), the second condition of the order is satisfied.  For third condition notice that if $\gamma \geq \delta_\alpha$, $\eta \in F_r \setminus F_{p_\alpha}$:
	\begin{enumerate}
		\item If $\eta \geq \beta_\alpha$ then $r(\eta,n_q)=1$ and $r(\gamma,n_q)=0$,
		\item If $\eta < \beta_\alpha$ then since $q\leq p_\alpha$, $s\subseteq n_q$ and $q\Vdash `` s\in \dot{B}_\alpha"$, there exists $i \in [n_\alpha,n_q)$ such that $q(\eta,i)=1$ but $i \notin s$ and $q(\beta_\alpha,i)=0$.
	\end{enumerate}
	Hence, $r \leq p_\alpha$. Thus:
	\begin{enumerate}
		\item $r \leq \bar{q} \Rightarrow r \Vdash `` s \in \dot{B}_\alpha "$,
		\item $r \leq p_\alpha \Rightarrow r \Vdash `` \dot{B}_\alpha \cap \mathcal{P}(\dot{T}_{\delta_\alpha} \setminus n_\alpha) = \varnothing "$,
		\item But $r \Vdash `` s \subseteq\dot{T}_{\delta_\alpha} "$.
	\end{enumerate}
	This is a contradiction.
\end{proof}
	
	Now, we find a nonstationary set $S \subseteq\omega_1$, $F \in [\omega_1]^{<\omega}$, and $n \in \omega$ such that for all $\alpha, \gamma \in S$:
	\begin{enumerate}
		\item $F = F_\alpha \cap \alpha$,
		\item $n = n_\alpha$,
		\item $p_\alpha \upharpoonright F \times n = p_\gamma \upharpoonright F \times n$,
		\item If $\alpha < \gamma$ then $\max(F_\alpha) < \gamma$.
	\end{enumerate}
	
	\begin{claim}
		Let $\alpha, \gamma \in S$, $\alpha<\gamma$, $q \leq p_\gamma$ with $F_q \cap \gamma \subseteq \alpha$. There exists $r \leq q, p_\alpha$ such that one of the following holds:
		\begin{enumerate}
			\item $r \Vdash `` \dot{B}_\alpha \cap \mathcal{P}({T}_{\delta_\gamma} \setminus n) = \varnothing "$,
			\item There exists $\eta \in F_q \setminus F_\alpha$ such that $r \Vdash `` {T}_\eta \setminus n \subseteq {T}_{\delta_\gamma} \cup \{n_q\} "$.
		\end{enumerate}
	\end{claim}
	
	\begin{proof}
		Let $\epsilon = \max(F)$. Find $\bar{r}$ such that:
		\begin{enumerate}
			\item $F_{\bar{r}} = F_\alpha \cup F_q$,
			\item $n_{\bar{r}} = n_q + 1$,
			\item $p_\alpha, q \subseteq \bar{r}$,
			\item $\forall \xi \in F_\alpha, \forall i \in [n,n_q)$ set $\bar{r}(\xi,i) = \bar{r}(\epsilon,i)$, and
			\item $\bar{r}(\xi,n_q) = 1 \Leftrightarrow \xi \in F_\alpha \setminus F_q$.
		\end{enumerate}
		We claim $\bar{r} \leq p_\alpha, q$. Let us start with $\bar r\leq p_\alpha$.
        The first condition of the order holds by construction. For the second condition, consider $\xi,\xi'\in F_\alpha$, $\xi<\xi'$ and $i\in[n,n_q)$. If $\xi'\leq \epsilon$, then the fact that $q\leq p_\gamma$ and $q\subseteq \overline r$ implies that if $\overline r(\xi,i)=1$ then $\overline r(\xi',i)=1$. If $\epsilon<\xi'$, then once again the fact that $q\leq p_\gamma$ and $q\subseteq \overline r$ implies that if $\overline r(\xi,i)=1$ then $\bar r(\epsilon,i)=1= \bar r(\xi',i)$. Finally, notice that $\xi\in F_\alpha\setminus F_q$ if and only if $\xi\in F_\alpha$ and $\xi\ge \alpha$. Therefore, $\bar{r}(\xi,n_q)=1$ implies $\bar{r}(\xi',n_q)=1$. For the third condition, consider  $\xi\in F_{\bar r}\setminus F_\alpha$ and $\xi'\in F_\alpha$ such that $\xi<\xi'$. Assume  $\xi\leq \epsilon$. Since $q\leq p_\gamma$, there is $i\in [n,n_q)$ such that $\bar r(\xi,i)=1$ and $\bar r(\epsilon,i)=0$. Notice that $\bar r(\epsilon,i)=\bar r(\xi',i)$, so we fulfill the condition in this case. Assume now $ \epsilon<\xi$.
        In this case $\epsilon<\xi'$, so $\alpha\le \xi'<\gamma$. Therefore, $\xi<\gamma$ so $\xi \in F_q\setminus F$. The fact that $q\leq p_\gamma$ implies there is $i\in [n,n_q)$ such that
        $\overline r(\xi,i)=1$ and
        $\overline r (\gamma,i)=0$ and that if $\overline r(\epsilon,i)=1$ then $\bar r(\gamma,i)=1$. Therefore $\bar r(\epsilon, i)=0$. Finally notice that $\bar r(\xi',i)=\bar r(\epsilon,i)$ by construction, so $\overline r(\xi,i)=1$ and
        $\overline r (\xi',i)=0$.
        
        For $\bar r\leq q$. Once again the first condition is trivial by construction. For the second one, consider $\xi,\xi'\in F_q$, $\xi<\xi'$. We get that $\bar r(\xi,n_q)=0=\bar r(\xi',n_q)$. For the third one, consider $\xi\in F_{\bar r}\setminus F_q$ and $\xi'\in F_q$ such that $\xi<\xi'$. In this case we get $\bar r(\xi,n_q)=1$ and $\bar r(\xi, n_q)=0$.

		If $\bar{r} \Vdash `` \dot{B}_\alpha \cap \mathcal{P}({T}_{\delta_\gamma} \setminus n) = \varnothing "$, set $r = \bar{r}$. Otherwise, there exist $s \subseteq\omega \setminus n$, $s \neq \varnothing$ and $r \leq \bar{r}$ such that $r \Vdash `` s \in \dot{B}_\alpha \wedge s \subseteq {T}_{\delta_\gamma} "$. Note that necessarily $s \subseteq n_r$. By the previous claim, there exists $\eta \in F_r \setminus F_\alpha$, $\eta < \beta_\alpha$ such that:
		\[
		r \Vdash `` {T}_\eta \setminus n \subseteq {T}_{\beta_\alpha} \cup s ".
		\]
		Also, $r \Vdash `` {T}_{\beta_\alpha} \setminus n \subseteq {T}_{\delta_\gamma} \cup \{n_q\} "$. Therefore,
		\[
		r \Vdash `` {T}_\eta \setminus n \subseteq {T}_{\beta_\alpha} \setminus n \cup s \subseteq {T}_{\delta_\gamma} \cup s \cup \{n_q\} = {T}_{\delta_\gamma} \cup \{n_q\} ".
		\]
	\end{proof}
	Since $S$ is stationary, there exists a limit ordinal $\gamma \in S$ . Let $G \subseteq\mathbb{P}_H$ be a generic filter with $p_\gamma \in G$. By genericity, in $V[G]$ there exist $\{(q_i,\alpha_i,r_i) : i \in \omega\}$ such that for all $i$:
	\begin{enumerate}
		\item $\alpha_i < \alpha_{i+1} < \gamma$,
		\item $q_{i+1} \leq q_i \leq p_\gamma$,
		\item $n_{q_{i+1}} > n_{q_i}$,
		\item $\alpha_i \in S$,
		\item $r_i \leq q_i$ and $r_i \in G$, and
		\item \begin{enumerate}
			\item either $r_i \Vdash `` \dot{B}_{\alpha_i} \cap \mathcal{P}(\dot{T}_{\delta_\gamma} \setminus n) = \varnothing "$, or
			\item there is $\eta_i \in F_{q_i} \setminus F_{\alpha_i}$, $\eta_i < \beta_{\alpha_i}$ such that $r_i \Vdash `` {T}_{\eta_i} \setminus n \subseteq {T}_{\delta_\gamma} \cup \{n_{q_i}\} "$.
		\end{enumerate}
       Moreover, we may assume the same case holds for all $i$.
	\end{enumerate}
	
	Proceed by cases:
	
	\textbf{Case 1:} For all $i\in \omega$, $r_i \Vdash `` \dot{B}_{\alpha_i} \cap \mathcal{P}({T}_{\delta_\gamma} \setminus n) = \varnothing "$.
	
	Recall $p_\gamma \Vdash`` \dot A_\gamma \subseteq \mathcal P(T_{\delta_\gamma})"$. Since $A_\gamma$ converges in the bounded topology to $\varnothing$, for all but finitely many $s\in A_\gamma$, $s\cap n=\varnothing$. Therefore, there exists $m$ such that for all $s \in A_\gamma$, if $s \cap n \neq \varnothing$ then $s \subseteq m$. Thus, in $V[G]$ we get that
$$
	s \in \dot B_{\alpha_i} \cap \dot A_\gamma 
	\Rightarrow s \in \dot B_{\alpha_i} \cap \mathcal{P}(T_{\delta_\gamma})
	\Rightarrow s \cap n \neq \varnothing 
	\Rightarrow s \subseteq m 
	\Rightarrow s \in \mathcal{P}(m).
	$$
	
	Hence, $\{ \xi < \gamma :\dot  A_\gamma \cap \dot B_\xi \subseteq \mathcal{P}(m) \}$ is  infinite in $V[G]$, so the gap is not quasi-Hausdorff.
	
	\textbf{Case 2:} For all $i \in \omega$, there exists $\eta_i \in F_{q_i} \setminus F_{\alpha_i}$, with $\eta_i < \beta_{\alpha_i}$, such that:
	\[
	r_i \Vdash `` {T}_{\eta_i} \setminus n \subseteq {T}_{\delta_\gamma} \cup \{ n_{q_i} \} ".
	\] 
	We claim that if \( i \neq j \) then \( \eta_i \neq \eta_j \). Suppose not, so there exist \( i \neq j \) such that \( \eta_i = \eta_j = \eta \). Working in $V[G]$,
	\[
	T_\eta \setminus n \subseteq T_{\delta_\gamma} \cup \{ n_{q_i} \} \quad \text{and} \quad T_\eta \setminus n \subseteq T_{\delta_\gamma} \cup \{ n_{q_j} \}.
	\]
	Since \( n_{q_i} \neq n_{q_j} \), it follows that
	\[
	T_\eta \setminus n \subseteq T_{\delta_\gamma}.
	\]
	However, \( \eta \in F_{q_i} \setminus F_{\alpha_i} \) and \( \eta_i < \beta_{\alpha_i} < \gamma \), so \( \eta \notin F_\gamma \), and since
	\[
	F_\gamma \cap \gamma = F = F_{\alpha_i} \cap \alpha_i \subseteq F_{\alpha_i},
	\]
	we have that
	\[
	p_\gamma \Vdash `` {T}_\eta \setminus n \nsubseteq {T}_\gamma ",
	\]
	which is a contradiction.
		
	Consider $X = \{n_{q_i} : i \in \omega\}$. By the previous argument $X$ is infinite. Since $\mathcal{T}$ is an increasing tower, we can find $\epsilon > \delta_\gamma$ such that $T_\epsilon \cap X$ is infinite.
	
	Let $m>n$ be such that $T_{\delta_\gamma} \setminus m \subseteq T_\epsilon$. Define $Y = \{ i : n_{q_i} \in T_\epsilon \wedge n_{q_i} > m \}$. Clearly $Y$ is infinite. For $i \in Y$, we have $T_{\eta_i} \setminus m \subseteq T_{\delta_\gamma}\setminus m\cup\{n_{q_i}\}\subseteq T_\epsilon\cup\{n_{q_i}\}=T_\epsilon$. Thus, the set $\{ \xi < \epsilon : T_\xi \setminus m \subseteq T_\epsilon \}$ is infinite, so $\mathcal{T}$ is not Hausdorff.
\end{proof}

\section{Regularity}

Studying regularity has been a hard task for us due to the lack of a nice description of a base for the topology. 
The following is a useful criterion for (non)-regularity.

\begin{lema}\label{regular-web} Assume that $\tau_\I$ is regular, and let $X\subseteq\I$ be weakly bounded. Then $\overline{X}$ is a compact weakly bounded set.   
\end{lema}

\begin{proof} Giver $X\subseteq \I$ a weakly bounded set in a regular $\I$, note first that $\tau$-closure  $\overline{X}\subseteq \I$ (if $\{I_n: n\in\omega\}\subseteq X$ converges to a set $Y$ then there is a subsequence $\{I_n: n\in A\}$ which is bounded and converges to $Y$, hence $Y\subseteq\bigcup_{n\in A}I_n\in\I$). In particular $\overline{X}$ is both the $\tau$ and the $\tau_I$-closure of $X$.

Now, assume that $\overline{X}$ is not weakly bounded, i.e. there is a strongly unbounded sequence $\{J_n: n\in\omega\}\subseteq \overline{X}$. By possibly going to a subsequence, we can assume that $\{J_n: n\in\omega\}$ converges in $\tau$ to $J\in\I$. We shall show that the $\tau_\I$-closed set $F=\{J_n: n\in\omega\}$ cannot be separated from the point $J$, contradicting regularity if $\tau_\I$. Let $U$ be a $\tau_\I$-open set containing $F$. For each $n$ there is a (bounded) sequence $C_n\subseteq X\cap U$ converging to $J_n$. Hence, there is a sequence $C\subseteq \bigcup_{n\in\omega}\subseteq X$ $\tau$-convergent to $J$. As $X$ is weakly bounded, $C$ is $\tau_\I$-convergent to $J$, hence there is no $\tau_\I$-open neighborhood of $J$ disjoint from $U$, and we have arrived at the desired contradiction.
\end{proof}

Note that $\tau_\mathcal I$ and the Cantor topology coincide on $\overline{X}$ coincide, and in particular, $\overline{X}$ is compact and metrizable in $\tau_\I$. The property that the closure of any weakly bounded set is also weakly bounded was also considered in \cite{bounded_top1} under the name \textit{web-closure property}, see \cite[Definition 4.5]{bounded_top1}.

We can also show that ideals of small cofinality are always zero-dimensional, so, in particular, regular.
    
\begin{teo}\label{p big implies z}
    Let  $\mathcal I$ be an ideal such that $\text{cof}(\mathcal I)= \kappa$.  If $\kappa<\mathfrak p$, then $\tau_\mathcal I$ is a zero-dimensional topology.
\end{teo}

\begin{proof}
    Let $U\subseteq \mathcal I$ be $\tau_\mathcal I$-open and $\varnothing\in U$. We define the forcing $\mathbb P_U$ as the set of all pairs $(W,I)$ such that $I\in \mathcal I$,  $W\subseteq \mathcal P(\omega )$ is clopen, $\varnothing\in W$, and $ W\cap  \mathcal P(I) \subseteq U$. Ordered by $(V,J) \leq (W,I)$ if $I\subseteq J$ and $V\cap \mathcal P(I)=W\cap \mathcal P(I)$.
    
\smallskip
   
   \textbf{Claim 1:} \emph{$\mathbb P$ is $\sigma$-centered.}

\smallskip

   Given a condition $p=(W,I)\in\mathbb P_U$, by the compactness of $W\cap \mathcal P(I)$ there is an $n_p\in\omega$ and $S_p\subseteq \mathcal P(n)$ such that $W\cap \mathcal P(I)=\{A\subseteq I: A\cap n\in S_p\}$. One can choose $n_p$ to be minimal and then $p$ uniquely determines both $n_p$ and $S_p$, and without loss of generality $W=\{A\subseteq \omega: A\cap n\in S_p\}$.
   
   Given $n\in\omega$ and $S\subseteq \mathcal P(n)$, let
     $$C_{n,S}=\{p=(W,I)\in \mathbb P_U: n_p=n\text{ and }S_p=S\}.$$ 
     We claim that the family $C_{n,S}\subseteq \mathbb P_U$ is centered. Let $W=\{A\subseteq \omega: A\cap n\in S\}$ and consider $p_0=(W,I_0), \dots p_n=(W,I_n)\in C_{n,S}$. Let $I=\bigcup_{i\leq n} I_i$. The set $W\cap\bigcup_{i\leq n} \mathcal P(I_i)$ is a compact subset of $\mathcal P(I)\cap U$ so  there is an $m\geq n$ and $T\subseteq 2^m$ such that 
     \begin{enumerate}
     \item $\{A\subseteq I: A\cap m\in T\}\subseteq U$, and 
         \item $W\cap\bigcup_{i\leq n} \mathcal P(I_i)=\{A\subseteq I: A\cap m\in T\}\cap \bigcup_{i\leq n} \mathcal P(I_i)$.
     \end{enumerate}
Let $W'=\{A\subseteq \omega: A\cap m\in T\}$. Then, by (1), $(W', I)\in\mathbb P_U$, and by (2), $(W', I)\leq (W, I_i)$ for every $i\leq n$. So each $C_{n,S}$ is centered, hence $\mathbb P$ is $\sigma$-centered.
\qed

\medskip

    For any $I\in \mathcal I$, let 
    $$D_I=\{(W,J)\in \mathbb P_U: I\subseteq J\}.$$ 
    
\smallskip
   
 \textbf{Claim 2:} \emph{For any $I\in \mathcal I$, $D_I$ is dense.}
 
\smallskip
   
 Consider $(W,I)\in \mathbb P_U$. first note that $W\cap \mathcal P(I)$ is a compact subset of $U\cap \mathcal P(J)$. Hence, there is an $n\in\omega$ such that for every $L\in W\cap \mathcal P(I)$ the open cone (in $\mathcal P(J)$)
$$\langle L, n\rangle \cap\mathcal P(J) =\{A\in  \mathcal P(\omega): A\cap n=L\cap n\}\cap \mathcal P(J)$$
is contained in $U\cap \mathcal P(J)$. Then let
$$W'=\bigcup_{L\in W\cap \mathcal P(I)} \langle L, n\rangle.$$

Then $(W',J)\in \mathbb P_U$  as $\varnothing \in W'$, $W'$ is clopen, and $W'\cap \mathcal P(J)\subseteq U$, and
$(W',J)\leq (W,I)$ since $I\subseteq J$ and $W\cap \mathcal P(I)=W'\cap \mathcal P(I)$. \qed

\smallskip

    Now, fix a family $(I_\alpha)_{\alpha<\kappa}$ cofinal in $\mathcal I$. Use that $\kappa<\mathfrak p$ to find a filter $G\subseteq \mathbb P_U$ such that for any $\alpha<\kappa$, $G\cap C_{I_\alpha}\neq \varnothing$. Let 
    $$V=\bigcup\{W\cap \mathcal P(I): (W,I)\in G\}.$$
The fact that $(I_\alpha)_{\alpha<\kappa}$ is cofinal in $\mathcal I$, implies  that $\varnothing\in V$, $V\subseteq U$ and $V$ is $\tau_\mathcal I$ clopen. Hence, $\varnothing$ has a local basis consisting of clopen sets and, by homogeneity of $(\I,\tau_\I)$, every element of $\I$ does, so the space is zero-dimensional.
\end{proof}

 On the other hand, it was proved by Dijkstra and van Mill in \cite{dijkstra-vanmill} that all tall $F_\sigma$ P-ideals with the submeasure metric (equivalently with the bounded topology) are homeomorphic to the \emph{complete Erd\H{o}s space}, hence, they are not zero-dimensional.

Since any zero-dimensional space is regular, and any Hausdorff tower has cofinality $\omega_1$, we get the following corollary.

\begin{cor} \label{independence-regularity}
    It is consistent with {\sf ZFC} that any Hausdorff tower induces an ideal with a regular topology.
\end{cor}

This result leads to the natural question: \emph{Does it follow from {\sf ZFC} that all Hausdorff towers are are regular?} We will show that this is not the case.

In what follows we denote the set of all ordinals below $\gamma$ by $\Lim(\gamma)$ and the fact that $A\setminus B\subseteq n$ by $A\subseteq_n B$.

\begin{teo}
 Let $\{f_{\alpha}:\alpha<\omega_1\}$ arbitrary such that $f_\alpha:\alpha\to \omega$. Then there is a Hausdorff gap $G=\{(A_\alpha,B_\alpha):\alpha<\omega_1\}$ such that for any $\alpha\in \Lim(\omega_1)$ there is $\{\alpha_n:n\in \omega\}\subseteq \alpha$ increasing and cofinal in $\alpha$ such that for any $n\in \omega$,
     \begin{enumerate}
     \item $f_\alpha(\alpha_n)\cap B_{\alpha_n}\subseteq B_\alpha$.
         \item $f_\alpha(\alpha_n)<\min(B_{\alpha_{n+1}})$.
     \end{enumerate}

\end{teo}

\begin{proof}
Fix $\{f_\alpha:\alpha\in \Lim(\omega_1)\}$. By recursion, we will build sequences $\{A_\alpha\}$ and $\{B_\alpha\}$ satisfying:

\begin{enumerate}
	\item For all $\alpha\in\omega_1$, $A_\alpha\cap B_\alpha=\varnothing$.
	\item For all $\alpha\in\omega_1$ and $n\in\omega$, the set $T_n(\alpha)=\{\beta<\alpha:A_\beta\subseteq_n A_\alpha\}$ is finite.
	\item For all $\alpha\in\omega_1$ and $n\in\omega$, the set $L_n(\alpha)=\{\beta<\alpha:A_\beta\cap B_\alpha\subseteq n\}$ is finite.
	\item For all $n\in\omega$, $|\{\alpha:\min A_\alpha=n\}|=\omega_1$.
	\item For all  $\alpha\in\Lim(\omega_1)$ there exists a subsequence $\{\alpha_n:n\in\omega\}\subseteq\alpha$  such that $f(\alpha_n)<\min B_{\alpha_{n+1}}$ and $f(\alpha_n)\cap B_{\alpha_n}\subseteq B_\alpha$.

    \item If $\alpha<\beta<\omega_1$ then $A_\beta\setminus A_\alpha, B_{\beta}\setminus B_\alpha$ are infinite.

    \item If $\alpha\in \Lim(\omega_1)\cup\{0\}$ then for every $F\in [\alpha+\omega]^{<\omega}$ and $n\in \omega$ there are infinite $m\in \omega$ such that 
    \begin{enumerate}
        \item $n<\min(A_{\alpha+m}),\min(B_{\alpha+m})$
        \item $A_{\alpha+m}$ is disjoint with $\bigcup_{\xi\in F}B_{\xi}$ and $B_{\alpha+m}$ is disjoint with $\bigcup_{\xi\in F}A_{\xi}$.
    \end{enumerate}
\end{enumerate}

The construction is nontrivial just at limit stages.

Let $\alpha$ be a limit ordinal. Fix an increasing sequence $(\delta_n)_{n\in \omega}$ cofinal in $\alpha$ (with $\delta_{-1=0}$). Assume we have constructed $\{A_{\xi},B_{\xi}:\xi<\alpha\}$ with the desired properties.

Given $F\in [\alpha]^{<\omega}$ we define: $A_F=\bigcup_{\xi\in F}A_\xi$, $B_{F}=\bigcup_{\xi\in F}B_\xi$.

By condition (7) we get that for every $F\in[\alpha]^{<\omega}$, $\forall m\in \omega$, the set $$\{\gamma<\alpha:m<\min(B_\gamma)\land A_F\cap B_\gamma=\varnothing\}$$

is cofinal.in $\alpha$

For $\gamma<\alpha$ let us denote $I_\gamma=f_\alpha(\gamma)\cap B_\gamma$

\textbf{Claim} There is $D\subseteq \omega$ such that

\begin{enumerate}
    \item $D$ is a pseudounion of $\{B_\gamma:\gamma<\alpha\}$.
    \item $D$ is almost disjoint to every element of $\{A_\gamma:\gamma<\alpha\}$.
    \item For every $m\in \omega$ the set $\{\gamma<\alpha:m<\min(B_\gamma)\land I_\gamma\subseteq D\}$ is cofinal.
\end{enumerate}

To do so fix an enumeration $\omega=\{m_i:i\in \omega\}$ where each natural number appears infinitely many times.

Recursively we build $(D_n)_{n\in \omega}$ such that for every $n\in \omega$:

\begin{enumerate}
    \item $D_n\subseteq D_{n+1}$.
    \item $B_{\delta_n}\subseteq^*D_n$ and $D_n$ is orthogonal to every element of $\{A_\gamma:\gamma<\alpha\}$.
    \item For every $i\leq n$, $A_{\delta_i}\cap D_n=A_{\delta_i}\cap D_i$.
    \item There is $\gamma_n<\omega_1$ such that 
    \begin{enumerate}
        \item $\delta_n<\gamma_n$.
        \item $m_n<\min(B_{\gamma_n})$.
        \item $I_{\gamma_n}\subseteq D_{n+1}$.
    \end{enumerate}
\end{enumerate}

Start with $D_0=B_{\delta_0}$, assume we have built $D_n$ fitting the hypothesis. We will first find $\gamma_{n+1}$ with property (4.b) and such that $B_{\gamma_{n+1}} \cap (\bigcup_{i\leq n}A_{\delta_i})=\varnothing$.

Now let $D_{n+1}=D_n\bigcup \big(B_{\delta_{n+1}}\setminus \bigcup_{i\leq n} A_{\delta_i}\big)\bigcup I_{\gamma_{n+1}}$. Such $D_{n+1}$ fits the requirements. Finally let $D=\bigcup_{n\in \omega}D_n$ and notice it fits the statement of the claim.
Let us fix $D$ as in the claim. Recursively we will find $(\alpha_n,l_n,a_n,b_n)_{n\in \omega}$ such that for every $n\in \omega$,

\begin{enumerate}
    \item $\delta_n<\alpha_n<\alpha$.
    \item $l_n<l_{n+1}$ are natural numbers.
    \item  $a_n,b_n:l_n\to 2$.
    \item $a_n\subseteq a_{n+1}$, $b_n\subseteq b_{n+1}$.
    \item $a_n^{-1}(\{1\})\cap b_n^{-1}(\{1\})=\varnothing$.
    \item $b_n^{-1}(\{1\})\subseteq D$.
    \item $a_n\restriction {\omega\setminus D}$ is the constant $1$.
    \item $I_{\alpha_{n}}\subseteq l_n$, $b_n\restriction{I_{\alpha_n}}$ is the constant $1$.
    \item $f_{\alpha}(\alpha_n)<\min(B_{\alpha_{n+1}})$.
    \item $A_{\alpha_n}\subseteq_{l_n}\omega\setminus D$, $B_{\alpha_n}\subseteq_{l_n}D$.

    \item $\forall i< n$, $a_n\restriction {A_{\alpha_i}\setminus l_i}$ is the constant 1.

    \item $\forall i< n$, $b_n\restriction{B_{\alpha_i}\setminus l_i}$ is the constant 1.

    \item Si $\xi \in (\delta_{n-1},\delta_n]\cap G_n(D^c)$ then there is $i\in B_{\xi}\setminus n$ such that $a_n(i)=1$.
    \item There is $j\in (l_{n-1},l_n)$ such that $a_n(j)=b_n(j)=0$. (where $l_{-1}=0$).
    
\end{enumerate}

We will start by finding $\alpha_0>\delta_0$ such that $I_{\alpha_0}\subseteq D$. Let $$i\in\bigcap \{B_{\xi}:\xi\in G_o(D^c)\cap(\alpha_0+1)\}\setminus A_{\alpha_0}.$$

Find $l_0$ such that 

\begin{enumerate}
    \item $I_{\alpha_0}\subseteq l_0$ and $i<l_0$.
    \item $A_{\alpha_0}\subseteq _{l_0}D^c$ and $B_{\alpha_0}\subseteq _{l_0}D$.
    \item There is $j\in D$ such that $i\neq j$ and $j\notin I_{\alpha_0}$.
\end{enumerate}

We will define $a_0,b_0:l_0\to 2$ where:

\begin{enumerate}
    \item $b_0\restriction{I_{\alpha_0}}$ is constant equal to 1 and $b_0\restriction{I_{\alpha_0}}$ is constant equal to 0.

    \item $b_0(j)=a_0(j)=0$.
    \item $a_0(i)=1$.
    \item Everywhere else $a_0$ es equal to 1 and $b_0$ is equal to 0.
\end{enumerate}

Now assume we have build the sequences up to $n$, let us find the elements corresponding to $n+1$.

Find $\alpha_{n+1}>\delta_{n+1},\delta_n$ such that $f(\alpha_n),l_n<\min(B_{\alpha_{n+1}})$ and $I_{\alpha_{n+1}}\subseteq D$. Consider the set

$$\bigcap \{B_\xi:\xi\in(\alpha_n,\alpha_{n+1}]\bigcap G_n(D^c)\}\setminus \bigcup_{i\leq n}{B_{\alpha_i}}$$

As $B_\beta\setminus B_\gamma$ is infinite for any $\gamma<\beta<\alpha$ we may choose $i$ in this set such that $n,l_n<i\in I_{\alpha_{n+1}}^c$. Now find $j\in \omega$ such that 
\begin{enumerate}
    \item  $j>l_n,i,\max(I_{\alpha_{n+1}})$.
    \item $j\notin\bigcup_{i\leq n}B_{\alpha_i}$.
    \item $j\in D$.

\end{enumerate}

Let $l_{n+1}\in \omega$ such that 

\begin{enumerate}
    \item $l_{n+1}>j$.
    \item $B_{\alpha_{n+1}}\subseteq_{l_{n+1}}D$, $A_{\alpha_{n+1}}\subseteq_{l_{n+1}}D^c$.
\end{enumerate}

Define $a_{n+1},b_{n+1}:l_{n+1}\to 2$ such that

\begin{enumerate}
    \item $a_n\subseteq a_{n+1}$ and $b_n\subseteq b_{n+1}$.
    \item $b_{n+1}\restriction{I_{\alpha_n}}$ is the constant  equal to 1 and $a_{n+1}\restriction{I_{\alpha_{n+1}}}$ is the constant equal to 0.
    \item $b_{n+1}(j)=a_{n+1}(j)=0$.
    \item $a_{n+1}(i)=1$ and $b_{n+1}(i)=0$.
    \item If $k\in \bigcup_{i\leq n}A_{\alpha_i}\cap [l_n,l_{n+1})$ then $a_{n+1}(k)=1$ and $b_{n+1}(k)=0$.
    \item If $k\in \bigcup_{i\leq n}B_{\alpha_i}\cap [l_n,l_{n+1})$ then $b_{n+1}(k)=1$ and $a_{n+1}(k)=0$.
    \item At any other element $a_{n+1}$ equals 1 and $b_{n+1}$ equals 0.
\end{enumerate}

This finishes the recursion.

Let $A_{\alpha}=\bigcup_{n\in \omega}a_n^{-1}(\{1\})$, $B_\alpha=\bigcup_{n\in \omega}b_n^{-1}(\{1\})$.

Then we get

\begin{enumerate}
    \item $A_\alpha\cap B_\alpha=\varnothing$.
    \item $B_\alpha\subseteq D$ and $D^c\subseteq A_\alpha$.
    \item $(A_\alpha\cup B_\alpha)^c$ is infinite.
    \item $A_\alpha$ is a pseudounion of $\{A_\gamma:\gamma<\alpha\}$ and $B_\alpha$ is a pseudounion of $\{B_\gamma:\gamma<\alpha\}$
\end{enumerate}

We are only missing the justification for $G$ to be a Hausdorff gap. As $D^c\subseteq A_\alpha$ then for every $n\in \omega$ $G_n(A_\alpha)\subseteq G_n(D^c)$. We claim $G_n(A_\alpha)\subseteq \delta_n$. Let $\xi>\delta_n$, if $\xi \notin G_n(D^c)$ then $\xi \notin G_n(A_\alpha)$. And if $\xi \in G_n(D^c)$ we can find $i\in \omega$ such that $\xi\in (\delta_{i-1},\delta_i)$. So we took care of it during the construction.
\end{proof}

As a direct consequence of the previous theorem we get:

\begin{cor} Assuming $\diamondsuit$, there is a Hausdorff tower $\mathcal T$ such that if $\mathcal I$ is the ideal generated by $\mathcal T$, then $\tau_\mathcal I$ is not regular.
\end{cor}

\begin{proof}
    Let $\{f_\alpha\in \omega^{\alpha+1}\restriction \alpha<\omega_1\}$ be a $\diamondsuit$-sequence. By the previous theorem there is a Hausdorff gap $G=\{(A_\alpha,B_\alpha):\alpha<\omega_1\}$ with the properties stated by the previous theorem. Consider $\mathcal T=\{B_\alpha:\alpha<\omega_1\}$, then $\mathcal T$ is a Hausdorff tower, see \cite{Hausdorfftowers}. Let $\mathcal I$ the ideal generated by it.

    By Theorem \ref{Hausdorffbasic}, $\mathcal T\subseteq \mathcal I$ is closed and discrete. Let $U$ be a $\tau_\mathcal I$-open set such that $\mathcal T\subseteq U$ and $\varnothing\notin U$. Then for any $\alpha<\omega_1$ there is $n_\alpha<\omega$ such that $[\min B_\alpha, n_\alpha)\cap B_\alpha \in U\cap \mathcal P(B_\alpha)$. Consider the map $f:\omega_1\to \omega$ defined by $f(\alpha)=n_\alpha$. The fact that the sequence $\{f_\alpha\in \omega^{\alpha+1}\restriction \alpha<\omega_1\}$ is a $\diamondsuit$-sequence implies there is $\alpha\in \Lim(\omega_1)$ such that $f\restriction\alpha=f_\alpha$. 

    The properties of $G$ imply there is an increasing $\{\alpha_m:m\in \omega\}$ such that for any $m\in \omega$,
      $[\min(B_{\alpha_m}),n_{\alpha_m})\cap B_{\alpha_m}\subseteq B_\alpha$ and
        $n_{\alpha_m}<\min(B_{\alpha_{m+1}})$.
        Let for any $m\in \omega$, $F_m=[\min(B_{\alpha_m}),n_{\alpha_m})\cap B_{\alpha_m}$. Then $\bigcup_{m\in \omega}F_m\subseteq B_\alpha\in \mathcal I$ and for any $m\in \omega$, $F_m\in U$. If necessary, refine so that that for any $m\in \omega$, $m<\min(F_m)$. Then by Lemma \ref{EasyRegularity}, $\tau_\mathcal I$ is not regular.
     \end{proof}

\begin{cor}
    It is independent of the {\sf ZFC} axioms whether every Hausdorff tower generates an ideal with a regular topology.
\end{cor}

\section{Group Topology}

As every metrizable space has metrizable square, every metrizable ideal has a group topology. It would be natural to ask for the converse. Outside the realm of P-ideals the question has a negative answer, as, for instance, $\varnothing\times \mathsf{Fin}$ is not a P-ideal but has a group topology and, consequently, it is a non-metrizable topological group. The fact that it is a topological group follows from it being countably generated and the fact that all $\sigma$-compact ideals admit a group topology \cite[Theorem 5.4]{bounded_top1} (it is easy to see that it is not a P-ideal). 

Nonetheless, $\varnothing\times \mathsf{Fin}$ is what is know as a $K_\sigma$ space. Recall that a topological space X is called $K_\sigma$ if it can be written as $X=\bigcup_{n\in \omega}K_n$, where every $K_n$ is compact. Similarly, a space $X$ is called $k_\omega$ if there is a sequence $(K_n)_{n\in \omega}$ such that $K\subseteq X$ is compact if and only if there is $n\in \omega$ such that $K\subseteq K_n$. It is easy to see that any $k_\omega$ space is $K_\sigma$, while the converse is false in general. It is also easy to see that if $X$ is $k_\omega$, then its square is $k_\omega$,hence, sequential (assuming the compact sets are metrizable).

Let us note that Shibakov and the second author recently proved \cite[Theorem 3]{hrusak-shibakov1} that assuming the \emph{Invariant Ideal Axiom} {\sf IIA}  the topology  $\tau_\I$ is a group topology if and only if it is either (1) metrizable, or (2) $K_\sigma$. For definable ideals they reach the same conclusion assuming the corresponding level of determinacy. Here we shall offer a direct {\sf ZFC} proof for Borel ideals:

\begin{teo} Given a Borel ideal $\I$,  $\tau_\I$ is a group topology if and only if 
\begin{enumerate}
    \item $\I$ is a P-ideal, or
 \item $\I$ is a countable union of compact weakly bounded sets.
\end{enumerate}
    \end{teo}
    
    \begin{proof} 
Assume that $\I$ is a group topology and consider the following game introduced by Louveau and Veli\v{c}kovi\'c
 in \cite{louveau-velickovic}:

 \medskip

{\small

\begin{tabular}{cccccc}
%& & & & & & &  \\
\multicolumn{1}{c|}{$I$} &$\mathcal X_0\in web(\I)$ & &$\mathcal X_1\in web(\I)$ & &\ldots  \\\hline
\multicolumn{1}{c|}{$II$}& &$a_{0}\in [\omega]^{<\omega}\setminus \overline{\mathcal X_0}$& &$a_{0}\in [\omega]^{<\omega}\setminus \overline{\mathcal X_1}, a_0\sqsubseteq a_{1}$& \ldots  \\
\end{tabular}}

 \medskip

	Player I wins if $ \bigcup_{i\in\omega} a_i\in\I^+$, otherwise Player II wins.

 \medskip

Note that WLOG, player I can play hereditary sets. As $\I$ is assumed to be a group, hence a regular space, by Lemma \ref{regular-web}, Player I has a winning strategy if and only ih $\I$ is the union of countably many compact weakly bounded sets.

Aiming for a contradiction, let us assume that player II has a winning strategy, and that $\I$ is a topological group but not a P-ideal. 

By a standard argument, a winning strategy for player II produces a tree $T\subseteq ([\omega]^{<\omega})^{<\omega}$
such that 
\begin{itemize}
    \item $succ_T(t)$  is a strongly unbounded set for every $t\in T$, 
     \item $f(i)\sqsubseteq f(i+1)$ for every $f\in[T]$ and $i\in\omega$, and
    \item $\bigcup_{i\in\omega} f(i)\in\I$ for every $f\in[T]$.
\end{itemize}

Enumerate the tree $T=\{t_n: n\in\omega\}$ and for each $n$ enumerate $succ_T(t_n)=\{ a^n_m: m\in\omega\}$, so that $\max a^n_m\leq \max a^n_{m+1}$. By possibly pruning the tree $T$ we  may assume that the inequality is strict, i.e. $\max a^n_m < \max a^n_{m+1}$. Then let for  $n,m\in\omega$ 
$$c^n_m=a^n_m\setminus \bigcup rng(t_n),$$ 
and
$$C_n=\{c^n_m: m\in\omega\}.$$
Consider the subspace $D=\bigcup_{n\in\omega} C_n\subseteq \I$. Notice for every $n\in \omega$, $C_n$ is closed discret and each $f\in [T]$ the sequence $$\{f(i+1)\setminus f(i): i\in\omega\}$$ is a partial selector of the $C_n$'s converging to $\varnothing$.

On the other hand, given that $\I$ is not a P-ideal, there is a family
$\{I_n:n\in\omega\}\subseteq \I$ of pairwise disjoint infinite sets without pseudounions in the ideal. Define for $m,n\in\omega$
$$J_m^n= (\bigcup_{j\leq n} I_j)\setminus (\max c_m^n +m+1)$$
and $S_n=\{ J^n_m: m\in\omega\}$, we obtain a closed copy 
$S= \bigcup_{n\in\omega} S_n\cup\{\varnothing\}\subseteq \I$ of the sequential fan $S_\omega$ inside $\I$, with the $S_n$ being the convergent sequences of the fan.

\smallskip

Now, consider the \emph{diagonal product} 
$$S*D=\{J^n_m \triangle  c^n_m: n,m\in\omega \}.$$

Since $\max c^n_m< \min J^n_m$, we get that $J^n_m \triangle  b^n_m=J^n_m \cup  b^n_m$.

\medskip

{\bf Claim 1:} {\it $\varnothing$ is an accumulation point of $S*D$.}\newline
This is because we assume that the group operation $\triangle$ is continuous. Indeed, given an open neighborhood $U$ of $\varnothing$ in $\I$, let $V$ be a smaller neighborhood such that 
$$V^2=\{I\triangle J: I,J \in V\}\subseteq U.$$
Since $S_n\to\varnothing$ in the bounded topology, there is an $h\in\omega^\omega$ such that
$J^n_j\in V$ for every $n\in\omega$ and $j\geq h(n)$. On the other hand, one can recursively construct a branch $f$ of $T$ such that  for every $k\in\omega$, if $f\restriction k=t_{n_k}$, then  if $g(k)$ is  such that $f(k)=a^{n_k}_{g(k)}$, then $g(k)> h(n_k)$. Notice that $(c^{n_k}_{g(k)})_{k\in \omega}$ is a sequence that converges to $\varnothing$. Therefore, there is $k\in \omega$ such that $c^{n_k}_{g(k)}\in V$. Furthermore, by the choice of $g$, $J^{n_k}_{g(k)}\in V$. Hence, $J^{n_k}_{g(k)}\triangle c^{n_k}_{g(k)}\in V^2\subseteq U$, that is, the diagonal product accumulates at $\varnothing$.\hfill\qed 

\medskip

{\bf Claim 2:} {\it $S*D$ contains no non-trivial convergent sequences.}\newline
To see this, first note that for each $n$, $S_n*C_n$ is strongly unbounded, hence, closed discrete, as for every $m$, $J^n_m\triangle c^n_m=J^n_m\cup c^n_m$, and $C_n=\{c^n_m: m\in\omega\}$ is strongly unbounded. So, if there were a non-trivial convergent sequence in $S*D$ there would be a bounded one which is a partial selector of the $S_n*C_n$, i.e. there would be an infinite set $A\subseteq\omega$ and for each $n\in A$  some $m_n\in\omega$ such that
$$J=\bigcup_{n\in A} J^n_{m_n}\triangle c^n_{m_n}=\bigcup_{n\in A} J^n_{m_n}\cup c^n_{m_n}\in\I.$$
This $J$, however, cannot be an element of $\I$ as it almost contains all of the $I_n$'s.\qed

Hence, $\I$ is not sequential, which is a contradiction. Borel determinacy concludes the direct implication.

\medskip

Assume now that $\mathcal I$ is either a $P$-ideal or a countable union of compact weakly bounded sets. If the former holds, then $\tau_\mathcal I$ is a metrizable topology, which implies $\mathcal I^2$ with the product topology is metrizable, therefore sequential. By Lemma \ref{Sequential Operation}, $\tau_\mathcal I$ is a group topology.

If the latter holds, consider $(K_n)_{n\in \omega}$ where for each $n\in \omega$, $K_n$ is weakly bounded and compact and $\mathcal I=\bigcup_{n\in \omega} K_n$. We may assume that each $K_n$ is hereditary and for each $n\in \omega$, $K_n\subseteq K_{n+1}$. 

\smallskip

{\bf Claim 3:} \emph{For any compact $K\subseteq \mathcal I$  there is $n\in \omega$ such that $K\subseteq K_n$}.
\newline
Assume otherwise, then we can find a sequence $(I_k)_{k\in \omega}\subseteq K$
 such that for any $n\in \omega$ $$\abs{\{k\in A:I_k\in K_n\}}\leq n.$$

Since the topology is sequential we can assume that the sequence $(I_k)_{k\in \omega}$ is convergent.
Therefore, there is $A\in [\omega]^{\omega}$ and $I\in \mathcal I$ such that for any $k\in A$, $I_k\subseteq I$. Therefore, if $I\in K_{n_0}$, $\abs{\{k\in A:I_k\in K_{n_0}\}}=\infty$, a contradiction.
\qed

\smallskip

By the previous claim $\mathcal I$ is $k_\omega$, therefore, $\mathcal I^2$ is also $k_\omega$. This implies that $\mathcal I^2$ is a sequential space. Finally, by
Lemma \ref{Sequential Operation}  $\tau_\mathcal I$ is a group topology.
\end{proof}
\smallskip

We will, from now on, restrict our attention to P-ideals. The following theorem follows from the fact that every P-ideal is a separable Fréchet space and the main theorem of \cite{HRUSAK2014193}. In what follows, for any $A\subseteq \mathcal I$ denote $A^2=\{I\triangle J: I,J\in A\}$.

\begin{teo}\label{Independency of metrizability}
    It is consistent with {\sf ZFC}  that every P-ideal with a group topology is metrizable.
\end{teo}

We will show next that it is also consistent that there are P-ideals with a group topology that is not metrizable.

For some of our examples, we will use the method of
\textit{construction and capturing schemes. }This is a technique developed by
Todorcevic in \cite{TODORCEVICConstruction}. This powerfull method allows us
to construct an object on $\omega_{1}$ in countably many steps using finite
approximations, rather than in the more usual way, which is a recursive
construction of uncountable lenght with countable approximations. We will now
recall the basic definitions and results of this topic that will be needed in
this text. We do not attempt to give a complete account of construction and
capturing schemes. Instead, we will restrict to mentioning only what will be
needed here. A more comprehensive account can be found in \cite{Const_sch} and
\cite{ForcingAxiomsandSchemes}. For further applications, see
\cite{TODORCEVICConstruction}, \cite{SchemesGaps} and \cite{KoszmiderSchemes}.
\begin{defi}
We say that a sequence $\left(  m_{k},n_{k+1},r_{k+1}\right)  _{k\in\omega}$
of triples of natural numbers is a \emph{type} if the following conditions
hold for every $k\in\omega:$

\begin{enumerate}
\item $m_{0}=1.$

\item $n_{k+1}\geq2.$

\item $m_{k}>r_{k+1}.$

\item $m_{k+1}=r_{k+1}+\left(  m_{k}-r_{k+1}\right)  n_{k+1}.$

\item For every $r\in\omega,$ there are infinitely many $k$ such that
$r=r_{k}.$
\end{enumerate}
\end{defi}
We remark that although these numerical properties of a type play an important
role in the background, the reader does not need to memorize them for the
applications in this article. 
In that follows we will use the, by now, standard notation: For $F,G\in [\omega_1]^{<\omega}$ we write $F<G$ if $\max F<\min G$. 

\begin{defi}
Let $\tau=\left(  m_{k},n_{k+1},r_{k+1}\right)  _{k\in\omega}$ be a type. We
say that $\mathcal{F=}\bigcup\limits_{k\in\omega}\mathcal{F}_{k}%
\subseteq\left[  \omega_{1}\right]  ^{<\omega}$ is a \emph{construction
scheme} \emph{(of type }$\tau$\emph{) }if the following conditions hold for
every $k\in\omega:$

\begin{enumerate}
\item $\mathcal{F}$ is cofinal in $\left[  \omega_{1}\right]  ^{<\omega}.$

\item Each $F\in\mathcal{F}_{k}$ has size $m_{k}.$

\item If $F,E\in\mathcal{F}_{k},$ then $F\cap E$ is an initial segment of both
$F$ and $E$.

\item If $F\in\mathcal{F}_{k+1},$ then there are (unique) $F_{0}%
,...,F_{n_{k+1}-1}\in\mathcal{F}_{k}$ such that:

\begin{enumerate}
\item $F=\bigcup\limits_{i<n_{k+1}}F_{i}.$

\item The family $\left\{  F_{0},...,F_{n_{k+1}-1}\right\}  $ forms a
$\triangle$-system with root $R\left(  F\right)  $, such that:

\begin{enumerate}
\item $\left\vert R\left(  F\right)  \right\vert =r_{k+1}$.

\item $R\left(  F\right)  <F_{0}\setminus R\left(  F\right)  <...<F_{n_{k+1}%
-1}\setminus R\left(  F\right)  .$
\end{enumerate}
\end{enumerate}
\end{enumerate}
\end{defi}

The family $\left\{  F_{0},...,F_{n_{k+1}-1}\right\}  $ above is called the
\emph{canonical decomposition of} $F.$ In
\cite{TODORCEVICConstruction} Todorcevic proved that for every type $\tau,$
there is a construction scheme of that type. We now recall some canonical
functions assocciated to a construction scheme.
\begin{defi}
Let $\mathcal{F}$ be a construction scheme.

\begin{enumerate}
\item The \emph{ordinal metric induced by} $\mathcal{F}$ is the function
$\rho:\left[  \omega_{1}\right]  ^{\leq2}\longrightarrow\omega$ where
$\rho\left(  \alpha,\beta\right)  $ is the least $k$ such that there is
$F\in\mathcal{F}_{k}$ for which $\alpha,\beta\in F.$

\item The $k$\emph{-closure of} $\alpha$ is defined as $\left(  \alpha\right)
_{k}=\left\{  \xi\leq\alpha\mid\rho\left(  \alpha,\xi\right)  \leq k\right\}
$ and the $k$\emph{-cardinality of} $\alpha$ is defined as $\left\Vert
\alpha\right\Vert _{k}=\left\vert \left(  \alpha\right)  _{k}\right\vert -1.$
\end{enumerate}
\end{defi}

Fix $\mathcal{F}$ a construction scheme $\alpha\in\omega_{1}$ and
$F\in\mathcal{F}_{k+1}$ with canonical decomposition $\left\{  F_{0}%
,...,F_{n_{k+1}-1}\right\}   $ such that $\alpha\in F.$ We now that either $\alpha\in R(F)$ or there is a unique $i<n_k$ such that $\alpha\in F_i\backslash R(F)$. We then define $$\Xi_\alpha(k):=\begin{cases}-1&\text{ if }\alpha\in R(F)\\
i&\text{ if }\alpha\in F_i\backslash R(F)\end{cases}$$ Of course, it can be proved that this definition does not depend on the choice of $F.$ Now, if $k=0$ we simply define $\Xi_\alpha(k)$ as $0$.

The existence of construction schemes can be proved in \textsf{ZFC }and they
are very useful for building combinatorial objects with interesting
properties. However, it is possible to endow them with stronger properties (no
longer provable from \textsf{ZFC}) that allow us to construct even nicer
combinatorial structures, such as Suslin trees or destructible gaps.

\begin{defi}
Let $\mathcal{F}$ be a construction scheme and $\alpha<\beta$ countable
ordinals. We say that $\alpha$ \emph{and }$\beta$\emph{ are} \emph{captured
(by }$\mathcal{F}$\emph{) at level} $k\in\omega$ if there is  $F\in\mathcal{F}%
_{k+1}$ with canonical decomposition $\left\{  F_{0},...,F_{n_{k+1}%
-1}\right\}  $ such that:

\begin{enumerate}
\item $\alpha\in F_{0}\setminus R\left(  F\right)  $ and $\beta\in
F_{1}\setminus R\left(  F\right)  .$

\item $\left\vert \alpha\cap F_{0}\right\vert =\left\vert \beta\cap
F_{1}\right\vert .$
\end{enumerate}
\end{defi}

In other words, both $\alpha$ and $\beta$ are in $F$ and both occupy the same
position relative to the blocks that compose $F,$ with $\alpha$ being in the
first block and $\beta$ in the second one. 

\begin{defi}
We say that $\mathcal{F}$ is a $2$\emph{-capturing scheme }if for every
uncountable $S\subseteq\omega_{1}$ and $l\in\omega,$ there is $k>l$ and
$\alpha,\beta\in S$ that are captured at level $k.$
\end{defi}

In \cite{Const_sch} it was proved that the $\Diamond$ principle of Jensen
implies that there are $2$-capturing schemes of every type (see also
\cite{TODORCEVICConstruction}). It is possible to extend the notion of capturing to finite subsets as follows: (see \cite{TODORCEVICConstruction} or \cite{SchemesGaps}
for a proof)
\begin{pro}
Let $\mathcal{F}$ be a $2$-capturing scheme and $S=\left\{  \left\{
\beta_{\alpha},\gamma_{\alpha}\right\}  \mid\alpha<\omega_{1}\right\}
\subseteq\left[  \omega_{1}\right]  ^{2}$ a pairwise disjoint family. There
are $\alpha<\alpha^{\prime},$ $k\in\omega$ and $F\in\mathcal{F}_{k+1}$ with
canonical decomposition $\left\{  F_{0},...,F_{n_{k+1}-1}\right\}  $ such that:

\begin{enumerate}
\item $\left\{  \beta_{\alpha},\gamma_{\alpha}\right\}  \subseteq
F_{0}\setminus R\left(  F\right)  $ and $\left\{  \beta_{\alpha^{\prime}%
},\gamma_{\alpha^{\prime}}\right\}  \subseteq F_{1}\setminus R\left(
F\right)  .$

\item $\left\vert \beta_{\alpha}\cap F_{0}\right\vert =\left\vert
\beta_{\alpha^{\prime}}\cap F_{1}\right\vert $ and $\left\vert \gamma_{\alpha
}\cap F_{0}\right\vert =\left\vert \gamma_{\alpha^{\prime}}\cap F_{1}%
\right\vert .$
\end{enumerate}
\end{pro}

Note that in the above situation, $\beta_{\alpha}$ and $\beta_{\alpha^{\prime
}}$ are capture, as well as $\gamma_{\alpha}$ and $\gamma_{\alpha^{\prime}}.$ We will need the following notion, which was
introduced in \cite{Hausdorfftowers}.
\begin{defi}
    Let $\mathcal T=\{A_\alpha:\alpha<\omega_1\}$ be a tower, we say it is \emph{Suslin} if for any $\Gamma\in[\omega_1]^{\omega_1}$ there are $\alpha,\beta \in \Gamma$ such that $A_\alpha\subseteq A_\beta$.
\end{defi}

Let $\mathcal T$ be a Suslin tower and $\mathcal I$ the ideal generated by $\mathcal T$. $\mathcal I$ is meager but is not analytic. It follows from Theorem \ref{Metrizability teo} that $\tau_\mathcal I$ is not metrizable.

We now recall a construction from \cite{Const_sch}.

\begin{pro}\label{Suslin tower}
Let $\mathcal{F}$ be a $2$-capturing scheme. There is a Suslin tower $\mathcal{T}%
=\left\{  A_{\alpha}:\alpha<\omega_{1}\right\}  $ such that
if $\alpha<\beta$ are captured by $\mathcal{F},$ then $A_{\alpha}\subseteq
A_{\beta}.$
\end{pro}

\begin{proof}
For every $\alpha<\omega_{1},$ define the function $f_{\alpha}\in
\omega^{\omega}$ given by $f_{\alpha}\left(  k\right)  =\left\Vert
\alpha\right\Vert _{k}.$ It is easy to see that $f_{\alpha}\leq^{\ast}%
f_{\beta}$ in case that $\alpha<\beta$ and $f_{\alpha}\leq f_{\beta}$ in case
$\alpha$ and $\beta$ are captured. Finally, define $A_{\alpha}=\left\{
\left(  n,m\right)  \mid n\leq f_{\alpha}\left(  m\right)  \right\}  $ and
$\mathcal{T}=\left\{  A_{\alpha}\mid\alpha<\omega_{1}\right\}  .$
\end{proof}

It is sometimes the case in infinite combinatorics that, on one hand, we need
the existence of a pathological object (which often can be constructed from
$\Diamond$), while on the other hand we need a fragment of Martin's axiom (the
most famous example of this situation is the solution of the Kat\v{e}tov
problem by Larson and Todorcevic in \cite{KatetovProblem}). This is the topic
of the paper \cite{ForcingAxiomsandSchemes}, in which a forcing axiom is
introduced that is compatible with the existence of capturing schemes. We will
review the necessary definitions and results from that article.

Let $\mathcal{F}$ be a $2$-capturing scheme and $\mathbb{P}$ a forcing. We say
that $\mathbb{P}$ \emph{preserves }$\mathcal{F}$, if $\mathcal{F}$ is still
$2$-capturing after forcing with $\mathbb{P}.$ By $\mathfrak{m}_{\mathcal{F}}$
we denote the \emph{Martin number associated to} $\mathcal{F},$ which is the
least Martin number of all ccc forcings that preserve $\mathcal{F}.$ In other
words, we have the following:

\begin{center}%
\begin{tabular}
[c]{lll}%
$\kappa<\mathfrak{m}_{\mathcal{F}}$ & if and only if & For every $\mathbb{P}$
ccc forcing that preserves $\mathcal{F}$\\
&  & and $\left\{  D_{\alpha}\mid\alpha<\kappa\right\}  $ dense subsets of
$\mathbb{P},$\\
&  & there is $G\subseteq\mathbb{P}$ a filter that intersects\\
&  & each $D_{\alpha}.$%
\end{tabular}

\qquad\qquad\ \ \ 
\end{center}

In \cite{ForcingAxiomsandSchemes} it is proved that it is consistent that
there is $2$-capturing scheme $\mathcal{F}$ for which $\omega_{1}%
<\mathfrak{m}_{\mathcal{F}}.$ It is also not hard to see that every $\sigma
$-centered forcing preserves all $2$-capturing schemes, so $\mathfrak{m}%
_{\mathcal{F}}\leq\mathfrak{p}.$ We quote the following result from
\cite{ForcingAxiomsandSchemes}, which is a useful criterion for checking
whether a forcing is ccc and preserves $\mathcal{F}.$ 

\begin{pro}
[\cite{ForcingAxiomsandSchemes}]Let $\mathcal{F}$ be a $2$-capturing scheme
and $\mathbb{P}$ a partial order. The following statements are equivalent:

\begin{enumerate}
\item $\mathbb{P}$ is ccc and preserves $\mathcal{F}.$

\item For every $\left\{  \left(  p_{\alpha},\gamma_{\alpha}\right)
\mid\alpha\in\omega_{1}\right\}  \subseteq\mathbb{P}\times\omega_{1}$ (such
that $\gamma_{\alpha}\neq\gamma_{\beta}$ for $\alpha\neq\beta$), there are
$\alpha<\beta$ such that:

\begin{enumerate}
\item $p_{\alpha}$ and $p_{\beta}$ are compatible.

\item $\gamma_{\alpha}$ and $\gamma_{\beta}$ are captured by $\mathcal{F}.$
\end{enumerate}
\end{enumerate}
\end{pro}

We can now prove the following:

\begin{teo} \label{non-met-group} If there is a $2$-capturing scheme $\mathcal F$ such that $\mathfrak{m}_\mathcal F>\omega_1$, then there is a Suslin tower $\mathcal T$ such that if $\mathcal I$ is the ideal generated by $\mathcal T$, then $\tau_\mathcal I$ is a group topology.
    
\end{teo}
\begin{proof}
Consider $\mathcal F$ a $2$-capturing scheme. Use the construction of Proposition \ref{Suslin tower} to construct a Suslin tower $\mathcal T=\{A_\alpha:\alpha<\omega_1\}$. Let $\mathcal I$ be the ideal generated by $\mathcal T$. For any $\tau_\mathcal I$ open set $U\subseteq \mathcal I$ such that $\varnothing\in U$, consider the following partial order:
    $$\mathbb P_U=\{(W,I):I\in \mathcal I,W^2\cap \mathcal P(I)\subseteq U, W \subseteq\mathcal P(\omega) \text{ is clopen and } \varnothing \in W\},$$
where $(W,I)\leq (W',I')$ if $I'\subseteq I$ and $W\cap \mathcal P(I')=W'\cap \mathcal P(I')$.

\smallskip

{\bf Claim 1:}  \emph{Given $I_0,\dots, I_n\subseteq  J\in \mathcal I$ and a clopen set $W$ such that  $(W,I_i)\in \mathbb P_U$, there is a clopen $W'$ such that $(W',J)\in \mathbb P_U$ and $(W',J)\leq (W,I_i)$.}

\smallskip

To see this, first note that $W^2\cap \mathcal P(I)$ is a compact subset of $U\cap \mathcal P(J)$. Hence, there is an $n\in\omega$ such that for every $L\in W^2\cap \mathcal P(I)$ the open cone (in $\mathcal P(J)$)
$$\langle L, n\rangle \cap\mathcal P(J) =\{A\in  \mathcal P(\omega): A\cap n=L\cap n\}\cap \mathcal P(J)$$
is contained in $U\cap \mathcal P(J)$. Then let
$$W'=\bigcup_{L\in W\cap \mathcal P(I)} \langle L, n\rangle.$$

Then $(W',J)\in \mathbb P_U$  as $\varnothing \in W'$, $W'$ is clopen, and $(W')^2\cap \mathcal P(J)\subseteq U$, and
$(W',J)\leq (W,I)$ since $I\subseteq J$ and $W\cap \mathcal P(I)=W'\cap \mathcal P(I)$.\qed

\smallskip

    {\bf Claim 2:} \emph{$\mathbb P_U$ is $ccc$ and preserves $\mathcal F$.}

\smallskip

    Let $((W_\alpha,I_\alpha),\gamma_\alpha)_{\alpha<\omega_1}\subseteq \mathbb P_U\times \omega_1$ such that $\gamma_\alpha\neq \gamma_\beta$ whenever $\alpha\neq\beta$.
    For any $\alpha<\omega_1$ there is $A_{\beta_\alpha}\in \mathcal T$ and $n_\alpha<\omega$ such that $I_\alpha\subseteq A_{\beta_\alpha}\cup n_\alpha$. By Claim 1, there is, for every $\alpha<\omega_1$, a clopen set $W'_\alpha$ such that $(W'_\alpha, A_{\beta_\alpha}\cup n_\alpha)\in \mathbb P_U$ and 
    $(W'_\alpha, A_{\beta_\alpha}\cup n_\alpha)\leq (W_\alpha, I_\alpha)$. By the pigeonhole principle there are $\Gamma\in [\omega_1]^{\omega_1}$, $n\in \omega$, and $W$ clopen in $\mathcal P(\omega)$ such that for any $\alpha\in \Gamma$, $n=n_\alpha$ and $W'_\alpha=W$. We work by cases:
    
\smallskip

    \textbf{Case 1.} There is $\Gamma'\in [\Gamma]^{\omega_1}$ and $\beta<\omega_1$ such that for all $\alpha\in \Gamma'$, $A_{\beta_\alpha}=A_\beta$.

\smallskip

    Consider $\alpha,\alpha'\in \Gamma'$ such that $\{\gamma_{\alpha}, \gamma_{\alpha'}\}$ are captured by $\mathcal F$. Then  
    $(W,A_\beta\cup n)\leq (W_\alpha,I_{\alpha}), (W_{\alpha'},I_{\alpha'})$.

\smallskip

 \textbf{Case 2.} There is $\Gamma'\in [\Gamma]^{\omega_1}$  such that $A_{\beta_\alpha}\neq A_{\beta_{\alpha'}}$ for all $\alpha\neq\alpha'\in \Gamma'$. 

\smallskip

 Consider $\alpha\neq\alpha'\in \Gamma'$ such that $\{\{\gamma_{\alpha},\beta_\alpha\}, \{\gamma_{\alpha'},\beta_{\alpha'}\} \}$ are captured by $\mathcal F$. Then both 
 $\{\gamma_{\alpha}, \gamma_{\alpha'}\}$ and 
 $\{\beta_\alpha, \beta_{\alpha'}\}$ are captured.
 By Proposition \ref{Suslin tower} if $\beta_\alpha<\beta_{\alpha'}$ then $A_{\beta_\alpha}\subseteq A_{\beta_{\alpha'}}$. So $(W,A_{\beta_{\alpha}}\cup n)\leq(W,A_{\beta_{\alpha'}}\cup n)$ and, in particular, $(W,A_{\beta_{\alpha}}\cup n)\leq (W,I_{\alpha}), (W,I_{\alpha'})$.\qed

\smallskip

Now consider for any $I\in \mathcal I$, 
$$D_I=\{(W,J)\in \mathbb P_U: I\subseteq J\}.$$
By Claim 1 this set is dense. Therefore, we may consider a filter $G\subseteq \mathbb P_U$ such that for any $\alpha<\omega_1$ and $n\in\omega$, $G\cap D_{A_\alpha\cup n}\neq \varnothing$. Let 
$$V=\bigcup\{W\cap\mathcal P(I): (W,I)\in G\}.$$. 

As $\{A_\alpha\cup n: \alpha<\omega_1$ and $n\in\omega\}$ is cofinal in $\mathcal I$ the set 
$V$ is  $\tau_\mathcal I$ open, $V^2\subseteq U$, and $\varnothing\in V$.

This implies that for any open neighborhood $U$ of $\varnothing$ there is an open neighborhood $V$ of $\varnothing$ such that $V^2\subseteq U$. Therefore, $\tau_\mathcal I$ is a group topology.
\end{proof}

From the results presented in this section it follows that:

\begin{cor}
    It is independent from the {\sf ZFC} axioms whether every P-ideal with a group topology is metrizable.
\end{cor}

We are now left with the question: \emph{If $\mathcal I$ is such that $\tau_\mathcal I$ is regular, is $\tau_\mathcal I$ a group topology?} What follows will show that, at least consistently, this is false.

\begin{defi}
    Let $\mathcal T=\{A_\alpha:\alpha<\omega_1\}$ be a tower. We say  $\mathcal T$ is 2-covering, if for any $\Gamma\in [\omega_1]^{\omega_1}$ and any $n\in \omega$ there is $\alpha<\omega_1$ and $\beta,\gamma\in \Gamma$ such that $$A_\alpha\subseteq (A_\beta\setminus n) \cup (A_\gamma\setminus n).$$
\end{defi}

\begin{pro}\label{No group 2-cov}
    Let $\mathcal T=\{A_\alpha:\alpha<\omega_1\}$ be a 2-covering Hausdorff tower, then the ideal generated by it does not have a group topology. 
\end{pro}
\begin{proof}
    Let $\mathcal I$ be the ideal generated by $\mathcal T$ and $U=\mathcal I\setminus \mathcal T$. The fact that $\mathcal T$ is Hausdorff implies that $\mathcal T$ as a subset of $\mathcal I$ is closed and unbounded. Therefore $U$ is open, and $\varnothing\in U$.

    \textbf{Claim} There is no $V\subseteq \mathcal I$, open neighborhood of $\varnothing$ such that $V^2\subseteq U$. 

Let $V \subseteq \mathcal I$, be an open neighborhood of $\varnothing$. For $\alpha<\omega_1$, $V\cap \mathcal P(A_\alpha)$ is an open neighborhood, in the Cantor topology, of $\varnothing$. Therefore, there is $n_\alpha\in \omega$ such that $\mathcal P(A_\alpha\setminus n_\alpha)\subseteq V\cap \mathcal P(A_\alpha)$.

By the pigeonhole principle there is $\Gamma\in[\omega_1]^{\omega_1}$ and $n\in \omega$ such that for any $\alpha<\omega_1$, $n_\alpha=n$. Use that $\mathcal T$ is 2-covering to find $\alpha<\omega_1$ and $\beta,\gamma\in \Gamma$ such that $$A_\alpha\subseteq (A_\beta\setminus n) \cup (A_\gamma\setminus n).$$

This fact implies that if $A^0_\alpha=(A_\beta\setminus n)\cap A_\alpha\in \mathcal P(A_\beta\setminus n)$, then $A_\alpha\setminus A^0_\alpha=A^1_\alpha\in \mathcal P(A_\gamma\setminus n)$. Therefore $A_\alpha\in V^2$. Which implies $V^{2}\nsubseteq U$.

The claim directly implies $\tau_\mathcal I$ cannot be a group topology.
    \end{proof}

\begin{teo}
    There is a 2-covering Hausdorff tower.
\end{teo}
\begin{proof}
    Fix an $(m_k,3,r_k)_{k\in \omega}$-construction scheme $\mathcal F$. Let $\alpha<\omega_1$ and $k\in \omega$. We say $\alpha$ is \emph{$k$-top} if $\norm{\alpha}_k=m_k$. Notice that if $\alpha$ is $k$-top and $l\leq k$, then $\alpha$ is $l$-top. Furthermore, note that if $k=\rho(\alpha,\alpha+1)$, then $\alpha$ is not $k$ top. Therefore, we may consider for any $\alpha<\omega_1$, $\text{nt}(\alpha)=\min\{l:\alpha \text{ is not } k\text{ top}\}$

    Fix $\alpha<\omega_1$ and $k\in \omega$, we define $A_\alpha(k)\subseteq \omega$, by cases.

    \textbf{Case 1} If $\alpha$ is $k$-top or  $\Xi_k(\alpha)=-1$, then $A_\alpha(k)=\varnothing$.
    
    \textbf{Case 2} If $\Xi_k(\alpha)=0$, then $A_\alpha(k)=\{4k,4k+2\}$.
    
    \textbf{Case 3} If $\Xi_k(\alpha)=1$, then $A_\alpha(k)=\{4k+1,4k+2\}$.

    \textbf{Case 4} If $\Xi_k(\alpha)=2$ and $\alpha$ is not $k$-top, then $A_\alpha(k)=\{4k,4k+3\}$.

    Notice  that if $\alpha,\beta,\gamma<\omega_1$, $k\in \omega$ are such that $\Xi_k(\alpha)=0$, $\Xi_k(\beta)=1$, and $\Xi_k(\gamma)=2$ but $\gamma$ is not $k$-top, then , $A_\alpha(k)\subseteq A_\beta(k)\cup A_\gamma(k)$.

    Let $A_\alpha=\bigcup_{k\in \omega}A_\alpha(k)$.

    We first prove some basic properties of the defined objects:

\smallskip

    \textbf{Claim 1}. \emph{For any $\alpha<\beta<\omega_1$.
    \begin{enumerate}
        \item $A_\alpha$ is infinite.
        \item If $k>\max\{\rho(\alpha,\beta),\text{nt}(\beta)$\}, then $A_\alpha(k)\subseteq A_\beta(k)$.
        \item If $\alpha$ is $k$-top, then for any $i\leq k$, $A_\alpha(i)=\varnothing$.
        \item If $\beta<\omega_1$ and $l\in \omega$ such that $l>\text{nt}(\beta)$, then
        $$\{\alpha<\beta: A_\alpha\setminus A_\beta\subseteq  l\}\subseteq \{\alpha<\beta: \rho(\alpha,\beta)\leq l\}.$$
    \end{enumerate}}

    For (1), if $A_\alpha\cap[4k,4(k+1))= \varnothing$, then  $\alpha$ is $k$ top or $\Xi_\alpha(k)=-1$. Then first condition fails infinitely often, while the second is true finitely many times. 

    For (2), the condition implies that there is $F\in \mathcal F_k$ such that $\alpha,\beta\in K$, furthermore, $\alpha,\beta$ are not $k$-top. If $\Xi(\alpha)=-1$, then $A_\alpha(k)=\varnothing$. In any other case $A_\alpha(k)=A_{\beta}(k)$.

    For (3). By definition, if $\alpha$ is $i$-top then $A_\alpha(i)=\varnothing$. Furthermore, if $\alpha$ is $k$-top, then for any $i\leq k$, $\alpha$ is $i$-top. The claim follows from these two observations. 

    For (4), let $\alpha<\beta$ such that $k=\rho(\alpha,\beta)>l$. Then $0\leq\Xi_\alpha(k)<\Xi_\beta(k)$ and $\beta$ is not $k$-top. We work by cases to show that $(A_\alpha\setminus A_\beta)\setminus l\neq \varnothing$.

    If $\Xi_\alpha(k)=0$ and $\Xi_\beta(k)=1$, then $l<4k\in A_\alpha\setminus A_\beta$.

    If $\Xi_\alpha(k)=0$ and $\Xi_\beta(k)=2$, then $l<4k+2\in A_\alpha\setminus A_\beta$.

    If $\Xi_\alpha(k)=1$ then $\Xi_\beta(k)=2$, and $l<4k+1\in A_\alpha\setminus A_\beta$.

We move now on to the central properties of the construction.

\smallskip

\textbf{Claim 2}. \emph{$\mathcal T=\{A_\alpha:\alpha<\omega_1\}$ is a Hausdorf tower.}

\smallskip

The fact that it is a tower follows from (2) of the previous claim. The fact that it is Hausdorff follows from (4).

\smallskip

\textbf{Claim 3}. \emph{$\mathcal T$ is $2$-covering.}

We will reduce this claim to two subclaims.

Fix $\Gamma\in[\omega_1]^{\omega_1}$ and $n\in \omega$. Find $\Gamma'\in[\Gamma]^{\omega_1}$, $l\in \omega$ such that for any $\beta,\gamma\in \Gamma'$:

\begin{enumerate}
    \item $\text{nt}(\beta)=l$.
    \item $\rho(\beta,\gamma)>\max\{l+1,n\}$.
    \item For all $i,j\in \omega$, if there is $\eta\in \Gamma'$, such that $\norm{\eta}_i=j$ then there are uncountably many $\delta\in \Gamma'$ such that $\norm{\delta}=j$.
\end{enumerate}

Fix $\beta,\gamma\in W_0$ with $\beta<\gamma$. Let $k=\rho(\beta,\gamma)$. Find $F\in \mathcal F_k$ with $\beta,\delta \in F$ and $F_0,F_1,F_2\in \mathcal F_{k-1}$ such that $F=F_0\cup F_1\cup F_2$. Let $\alpha=\max(F_0)$. Then $\alpha$ is $(k-1)$-top and $\beta,\gamma$ are not. The former fact implies for any $i\leq k$, $A_\alpha(k)=\varnothing$.

We will now show for any $ k\le j$, $A_\alpha(j)\subseteq A_\beta(j)\cup A_\gamma(j)$.

For $j=k$. If $\beta\in F_0$, then $A_\alpha(k)=A_\beta(k)$, if $\beta\notin F_0$, then as $\rho(\beta,\gamma)=k$, then $\beta\in F_1$ and $\gamma\in F_2$, so $A_\alpha(k)\subseteq A_\beta(k)\cup A_\gamma(k)$.

For $j>k$, then $j>\max\{\rho(\alpha,\beta),\text{nt}(\beta)\}$. By (4) of the previous claim $A_\alpha(k)\subseteq A_\beta(k)$.

As $k>n$, we conclude: 
$$A_\alpha=\bigcup_{k\leq j}A_\alpha(k)\subseteq \bigcup_{k\leq j}(A_\beta(k)\cup A_\gamma(k))\subseteq (A_\beta\setminus n)\cup (A_\gamma \setminus n).$$
\end{proof}

\begin{cor}\label{non-group-reg}
    It is consistent with {\sf ZFC} that there is a P-ideal $\mathcal I$ such that $\tau_\mathcal I$ is regular but is not a group topology.
\end{cor}
\begin{proof}

Assume $\omega_1<\mathfrak p$.
    Let $\mathcal T$ be a $2$-covering tower and $\mathcal I$ the ideal generated by it. By Proposition \ref{No group 2-cov} $\mathcal I$ is not a group topology. By Theorem \ref{p big implies z} and the cardinal assumption $\mathcal I$ has a zero dimentional topology, so, in particular $\mathcal I$ has a regular topology.
\end{proof}

\begin{center}
    
\textbf{AI disclosure}
\end{center}
 AI was not used in any form during the preparation of the article.

\bibliographystyle{plain}
\bibliography{references}
%\printbibliography
\end{document}